\documentclass[mathpazo]{cicp}

\usepackage{mathtools}
\usepackage{empheq}
\usepackage{hyperref}
\usepackage{booktabs}
\usepackage{multirow}
\usepackage{subcaption}
\usepackage{placeins}
\usepackage{xcolor}

\newcommand{\bm}{\boldsymbol}

\makeatletter
\let\ps@firstpage\ps@plain
\makeatother
\begin{document}

\title{Numerical methods for the Gross--Pitaevskii equation with pump and decay}

\author[Y.~Cai et~al.]{
    Yongyong Cai\affil{1},
    Yingda Chen\affil{2},
    Yingkai Li\affil{1}\comma\corrauth,
    and Xinran Ruan\affil{3}
}

\address{
    \affilnum{1}\ Laboratory of Mathematics and Complex Systems,
    School of Mathematical Sciences, Beijing Normal University,
    Beijing 100875, P.R. China. \\
    \affilnum{2}\ School of Materials Science and Engineering, Taizhou University, Taizhou 318000, P. R. China \\
    \affilnum{3}\ School of Mathematical Sciences, Capital Normal University, Beijing 100048, P.R. China.
}

\emails{
    {\tt yongyong.cai@bnu.edu.cn} (Y.~Cai),
    {\tt chenyd@tzc.edu.cn} (Y.~Chen),
    {\tt yingkai.li@mail.bnu.edu.cn} (Y.~Li),
    {\tt xinran.ruan@cnu.edu.cn} (X.~Ruan)
}

\begin{abstract}
The Gross--Pitaevskii equation (GPE) with pump and decay describes the dynamics of exciton-polariton condensates, which are nonequilibrium systems.
It generally conserves neither mass nor the standard GPE energy, while stationary states must satisfy a global pump--decay balance.
Using a common Fourier pseudospectral discretization in space, we construct second-order time-splitting, Crank--Nicolson, and exponential wave integrator schemes.
We compare their accuracy, computational efficiency, and long-time behavior.
Under suitable regularity assumptions, we establish fully discrete error estimates for all three schemes, showing second-order convergence in time and spectral accuracy in space over finite time intervals.
The Crank--Nicolson scheme is proved to preserve discrete stationary states up to a global phase factor under a time-step restriction.
Long-time simulations indicate that the numerical solutions can approach relatively stable regimes that may differ across discretizations.
Refinement studies and auxiliary comparisons suggest that the system may admit multiple long-time states.
For the computed long-time states with layered vortex structures, vortex tracking reveals radial differences in mean angular velocity, indicating nonrigid rotation.
\end{abstract}

\ams{65M15, 65M70}

\keywords{Gross--Pitaevskii equation with pump and decay,
Fourier pseudospectral methods, second-order time discretization,
stationary-state preservation, long-time dynamics.}

\maketitle

\section{Introduction}
Bose--Einstein condensation (BEC) is a collective quantum phenomenon characterized by the macroscopic occupation of a single-particle state \cite{ref3,ref4,ref5}. It was predicted for an ideal Bose gas in 1924--1925 on the basis of quantum statistics. The first experimental realization of BEC in a dilute atomic gas was achieved in 1995 with ultracold ${}^{87}\mathrm{Rb}$ atoms \cite{ref1}, followed later that year by its realization in a gas of ${}^{23}\mathrm{Na}$ atoms \cite{ref2}.

The ultralow temperatures required for BEC in dilute atomic gases motivate the study of solid-state systems in which condensation can occur at higher temperatures. Planar semiconductor microcavities provide such a solid-state platform, supporting the condensation of exciton-polaritons --- hybrid light--matter quasiparticles formed by strong coupling between quantum-well excitons (bound electron--hole pairs) and cavity photons \cite{ref10,ref11}. In planar microcavities, exciton-polaritons form an effectively two-dimensional system and approximately obey Bose statistics at low densities \cite{ref11}. The small effective mass of exciton-polaritons facilitates condensation at cryogenic temperatures, and experimental evidence was reported in \cite{ref7}.
Since exciton-polaritons have a finite lifetime, the condensate must be sustained by an external pump and therefore constitutes a nonequilibrium system \cite{ref8}.
A nonresonantly pumped polariton condensate can be described by the dimensionless Gross--Pitaevskii equation (GPE) with pump and decay \cite{ref9}
\begin{equation}
    \label{eq:cgpe-evolution}
    \begin{aligned}
        i\partial_t\psi(\bm x,t)
        &=-\frac12\Delta\psi(\bm x,t)
        +V(\bm x)\psi(\bm x,t)
        +\beta|\psi(\bm x,t)|^2\psi(\bm x,t)\\
        &\quad+i\bigl(G(\bm x)-\sigma|\psi(\bm x,t)|^2\bigr)\psi(\bm x,t),
        \qquad \bm x\in\mathbb R^2,\quad t>0.
    \end{aligned}
\end{equation}
Here, $\psi=\psi(\bm x,t)$ is the condensate wave function, $V(\bm x)$ is the trapping potential, $G(\bm x)$ is the effective pumping profile, $\beta\in\mathbb R$ is the interaction coefficient, and $\sigma\ge0$ is the nonlinear decay coefficient.
Both $V$ and $G$ are real-valued and time-independent.
Following previous studies of the GPE with pump and decay \cite{ref9,ref12,ref13}, we restrict attention to nonnegative effective pumping profiles $G(\bm x)\ge0$.

When $G(\bm x)\equiv0$ and $\sigma=0$, the GPE with pump and decay reduces to the conservative GPE, whose stationary states have been extensively studied both theoretically \cite{ref45,ref16} and numerically \cite{ref46,ref47}.
Compared with the conservative case, studies of stationary states for the GPE with pump and decay remain relatively limited.
Stationary states and their linear stability have been studied numerically in \cite{ref12}, while a perturbative existence result under harmonic confinement was established in \cite{ref44}.
The pump and decay terms describe the gain and loss of condensate particles, respectively, so the total mass is generally not conserved, and stationary states must satisfy a global pump--decay balance.
A related dynamical question is whether the system can evolve toward a stationary state or, more generally, a relatively stable long-time regime under the competing effects of pump and decay.
This motivates the development of accurate and efficient numerical methods for simulating the dynamics of \eqref{eq:cgpe-evolution}.

Established numerical methods for the conservative GPE provide a natural starting point for discretizing the GPE with pump and decay.
Spatial discretizations include finite-difference, finite-element, spectral, and pseudospectral methods \cite{ref16,ref22,ref26}.
For time integration, time-splitting methods are widely used owing to their computational efficiency and ease of implementation.
Bao et al. \cite{ref15} combined Strang splitting \cite{ref18} with Fourier spectral discretization to solve the GPE.
Bao and Shen \cite{ref17} developed a fourth-order time-splitting scheme with Laguerre--Hermite pseudospectral discretization in space.
For rotating condensates, Bao et al. \cite{ref19} proposed a time-splitting generalized-Laguerre--Fourier--Hermite pseudospectral method.
Crank--Nicolson (CN) schemes provide another widely used approach.
CN-type finite-element methods were studied by Akrivis et al. \cite{ref20} for nonlinear Schr\"odinger equations and by Henning and M{\aa}lqvist \cite{ref22} for the GPE with angular momentum rotation.
Bao and Cai \cite{ref21} analyzed a CN finite-difference scheme for the rotating GPE in two and three dimensions.
Exponential integrators incorporate the linear evolution through operator exponentials and approximate the integral term in the variation-of-constants formula \cite{ref24}.
Celledoni et al. \cite{ref23} developed symmetric exponential integrators and applied them to the cubic nonlinear Schr\"odinger equation.
Bao and Wang \cite{ref25} analyzed a first-order exponential wave integrator (EWI) combined with Fourier spectral discretization for nonlinear Schr\"odinger equations with low-regularity potentials and nonlinearities.
Numerical methods have also been developed for the GPE with pump and decay and related open-dissipative models of polariton condensates.
Sierra et al. \cite{ref12} employed a Strang-splitting Fourier spectral method for \eqref{eq:cgpe-evolution}.
Moxley et al. \cite{ref39} developed a generalized finite-difference time-domain scheme for multidimensional open-dissipative GPEs.
For a related condensate--reservoir model, Gargoubi et al. \cite{ref40} combined finite differences in space with a fourth-order Runge--Kutta method in time.

For the GPE with pump and decay, the treatment of gain and loss varies across time discretizations.
Their error analysis requires boundedness and stability estimates that account for pump-induced growth and nonlinear dissipation.
Moreover, convergence over finite time intervals does not by itself ensure preservation of discrete stationary states and their pump--decay balance.
These issues motivate a systematic analysis and comparison of different time discretizations in terms of accuracy, computational efficiency, stationary-state preservation, and long-time behavior.

In this work, we construct and compare second-order time-splitting, Crank--Nicolson, and exponential wave integrator schemes for the GPE with pump and decay \eqref{eq:cgpe-evolution}, using a common Fourier pseudospectral discretization in space.
The resulting schemes are denoted by TSFP, CNFP, and EWIFP, respectively.
Our main contributions are as follows.
\begin{enumerate}
    \item Under suitable regularity assumptions, we establish fully discrete error estimates for the three schemes over finite time intervals, showing second-order convergence in time and spectral accuracy in space.
    Short-time numerical experiments confirm the theoretical convergence results and show that TSFP is the most computationally efficient scheme at comparable error levels in the tests considered.

    \item We prove that, for sufficiently small time steps, CNFP preserves discrete stationary states up to a global phase factor, thereby preserving their density profiles and discrete pump--decay balance.
    TSFP and EWIFP do not generally share this property.
    Long-time evolution tests starting from a discrete stationary state numerically confirm these results.

    \item In long-time simulations using TSFP and CNFP with fixed model parameters and initial data, different discretizations may yield distinct and relatively stable long-time states whose global diagnostics exhibit small oscillations or slow drifts.
    This sensitivity is also observed in the temporal and spatial refinement studies and auxiliary comparisons, providing numerical evidence that the system may admit multiple long-time states.
    For the computed long-time states with layered vortex structures, vortex tracking reveals radial differences in mean angular velocity, indicating nonrigid rotation.
\end{enumerate}

The remainder of this paper is organized as follows.
Section~\ref{sec:model-properties} presents the mass and energy evolution laws and stationary-state conditions for the GPE with pump and decay.
Section~\ref{sec:spatial-discretization} introduces domain truncation and Fourier pseudospectral discretization, together with properties of the resulting semidiscrete system.
Section~\ref{sec:time-discretization} presents the three time discretizations, their mass evolution and stationary-state preservation properties, and fully discrete error estimates.
Section~\ref{sec:experiments} reports numerical experiments on accuracy, computational efficiency, stationary-state preservation, and long-time dynamics.
Section~\ref{sec:conclusion} concludes the paper.

Throughout this paper, $C>0$ denotes a generic constant that may change from line to line.

\section{Model properties and stationary states}
\label{sec:model-properties}
Unlike the conservative GPE, the GPE with pump and decay generally conserves neither mass nor the standard GPE energy.
Its stationary states must satisfy both the stationary equation and a global pump--decay balance condition.

\subsection{Mass and energy evolution}
\label{subsec:model-mass}
The mass is defined by
\begin{equation}
    \label{eq:mass}
    M(t)=\int_{\mathbb R^2}|\psi(\bm x,t)|^2\,\mathrm d\bm x.
\end{equation}
The standard GPE energy \cite{ref16} is defined as
\begin{equation}
    \label{eq:energy}
    E(t)=\int_{\mathbb R^2}
    \left[
        \frac12|\nabla\psi(\bm x,t)|^2
        +V(\bm x)|\psi(\bm x,t)|^2
        +\frac{\beta}{2}|\psi(\bm x,t)|^4
    \right]\,\mathrm d\bm x.
\end{equation}
We also define the pump--decay functional by
\begin{equation}
    \label{eq:gain-loss-functional}
    \mathcal P(v)
    =\int_{\mathbb R^2}
    \bigl(G(\bm x)-\sigma|v(\bm x)|^2\bigr)
    |v(\bm x)|^2\,\mathrm d\bm x.
\end{equation}
Assuming sufficient regularity and spatial decay, differentiation and integration by parts yield
\begin{equation*}
    \frac{\mathrm d}{\mathrm dt}M(t)
    =2\mathcal P\bigl(\psi(\cdot,t)\bigr)
\end{equation*}
and
\begin{equation*}
    \frac{\mathrm d}{\mathrm dt}E(t)
    =2\operatorname{Re}\int_{\mathbb R^2}
    \bigl(G-\sigma|\psi|^2\bigr)\overline{\psi}
    \left[
        -\frac12\Delta\psi
        +(V+\beta|\psi|^2)\psi
    \right]\,\mathrm d\bm x.
\end{equation*}
In the conservative case $G\equiv0$ and $\sigma=0$, both right-hand sides vanish.
In the presence of pump or decay, mass and the standard GPE energy are generally not conserved.

\subsection{Stationary states}
\label{subsec:model-stationary}
A stationary solution of \eqref{eq:cgpe-evolution} takes the form $\psi(\bm x,t)=e^{-i\mu t}\phi(\bm x)$,
where $\mu\in\mathbb R$ is the chemical potential and $\phi$ is a time-independent complex-valued function that decays sufficiently rapidly at infinity.
Substitution into \eqref{eq:cgpe-evolution} yields
\begin{equation}
    \label{eq:stationary-state}
    \mu\phi
    =-\frac12\Delta\phi
    +(V+\beta|\phi|^2)\phi
    +i(G-\sigma|\phi|^2)\phi,
    \qquad \bm x\in\mathbb R^2.
\end{equation}
We call $\phi$ a stationary state.
Since $\mu$ is real, the density $|\psi(\bm x,t)|^2=|\phi(\bm x)|^2$ and the total mass are independent of time.
The mass evolution law therefore gives the global pump--decay balance
\begin{equation}
    \label{eq:stationary-balance}
    \mathcal P(\phi)
    =\int_{\mathbb R^2}\bigl(G(\bm x)-\sigma|\phi(\bm x)|^2\bigr)|\phi(\bm x)|^2\,\mathrm d\bm x
    =0.
\end{equation}
This is a necessary condition for a stationary state.
Since time discretization may alter the density profiles of discrete stationary states and disrupt their pump--decay balance, stationary-state preservation is an important criterion for evaluating numerical schemes for long-time dynamical simulations.

\section{Spatial discretization}
\label{sec:spatial-discretization}
The trapping potential $V(\bm{x})$ provides spatial confinement of the condensate; accordingly, we assume that, over the time interval of interest, the wave function $\psi(\bm{x},t)$ decays rapidly as $|\bm{x}|\to\infty$.
In practical computations, we therefore truncate the whole space $\mathbb{R}^2$ to a sufficiently large rectangular domain $\Omega=[l_x,r_x]\times[l_y,r_y]$, chosen so that $\psi$ remains negligible near $\partial\Omega$, and impose periodic boundary conditions.
The resulting truncated problem reads
\begin{equation}
  \label{eq:cgpe-truncated}
  \left\{
  \begin{aligned}
    &i\partial_t\psi(\bm{x},t) = -\frac{1}{2}\Delta\psi(\bm{x},t) + V(\bm{x})\psi(\bm{x},t) +\beta|\psi(\bm{x},t)|^2\psi(\bm{x},t)\\
    &\qquad \qquad \qquad + i\bigl(G(\bm{x})-\sigma|\psi(\bm{x},t)|^2\bigr)\psi(\bm{x},t),
       \qquad \bm{x}\in\Omega,~t\geq0,\\
    &\psi(\bm{x},0)=\psi_0(\bm{x}),
       \qquad \bm{x}\in\Omega.
  \end{aligned}
  \right.
\end{equation}
Hereafter, $\psi = \psi(\bm x,t)$ denotes the solution of the truncated problem \eqref{eq:cgpe-truncated} with periodic boundary conditions.

\subsection{Fourier pseudospectral discretization}
\label{subsec:fourier-discretization}
We apply the Fourier pseudospectral method \cite{ref27,ref28,ref29} for spatial discretization.
For positive even integers $N_x,N_y$, we denote $\bm{N}=(N_x,N_y) \in \mathbb{Z}^2$ and define the grid index set
  \begin{equation*}
    \mathcal{J}_{\bm{N}}
    =\{\,(j,k)\in\mathbb{Z}^2~|~ 0\leq j\leq N_x-1, ~0\leq k\leq N_y -1\,\}.
  \end{equation*}
The mesh widths are defined by $h_\alpha=(r_\alpha-l_\alpha)/N_\alpha$ for $\alpha=x,y$.
Thus the grid point set is given by
\begin{equation*}
    \mathcal{G}_{\bm{N}} = \{\,(x_{j},y_{k}) \coloneqq (l_x + jh_x, l_y + kh_y),~(j,k) \in \mathcal{J}_{\bm{N}}\,\}.
\end{equation*} 
For convenience, we write $\bm{j}=(j,k)$ and $\bm{x}_{\bm{j}}=(x_j,y_k)$.
The Fourier index set is defined as 
\begin{equation*}
    \mathcal{T}_{\bm{N}} = \{\,(p,q)\in\mathbb{Z}^2~|~-\frac{N_x}{2}\leq p\leq \frac{N_x}{2}-1,~-\frac{N_y}{2}\leq q \leq \frac{N_y}{2}-1\,\}.
\end{equation*}
For any $(p,q) \in\mathbb{Z}^2$, the Fourier basis functions on $\Omega$ are defined by 
\begin{equation*}
%   \label{eq:fourier-basis}
  e_{\bm{k}}(\bm{x})
  = e^{i\xi_{p}^x(x - l_x)}e^{i\xi_{q}^y(y - l_y)},\qquad \bm{k} = (p,q), ~\bm{x} = (x,y),
\end{equation*}
with $\xi_{p}^x = \frac{2\pi p}{r_x - l_x}, \xi_{q}^y = \frac{2\pi q}{r_y - l_y}$.
These functions form an orthogonal basis of $L^2(\Omega)$ and satisfy
\begin{equation*}
%   \label{eq:fourier-eigenvalues}
  -\Delta e_{\bm{k}}=\xi_{\bm{k}}e_{\bm{k}},
  \qquad
  \xi_{\bm{k}} \coloneqq (\xi_{p}^x)^2 + (\xi_{q}^y)^2.
\end{equation*}
We denote the Fourier approximation space and the space of complex-valued grid functions by
\begin{equation*}
%   \label{eq:spatial-spaces}
  \begin{aligned}
    X_{\bm{N}}
    =\operatorname{span}
      \{e_{\bm{k}}~|~\bm{k}\in\mathcal{T}_{\bm{N}}\},\qquad
    Y_{\bm{N}}
    =\{v=(v_{\bm{j}})_{\bm{j}\in\mathcal{J}_{\bm{N}}} ~|~
        v_{\bm{j}}\in\mathbb{C}\}.
  \end{aligned}
\end{equation*}
For any $v,w\in Y_{\bm{N}}$, the discrete inner product and norms are defined by
\begin{equation*}
%   \label{eq:discrete-norms}
  \begin{aligned}
    (v,w)_h
    =h_xh_y\sum_{\bm{j}\in\mathcal{J}_{\bm{N}}}
      v_{\bm{j}}\overline{w_{\bm{j}}},
      \qquad
    \|v\|_h = (v,v)_h^{1/2},
    \qquad
    \|v\|_{h,\infty}
    =\max_{\bm{j}\in\mathcal{J}_{\bm{N}}}|v_{\bm{j}}|.
  \end{aligned}
\end{equation*}
For continuous functions $v,w\in C(\Omega)$, we use the same notation for the discrete inner product and norms of their grid values $v_{\bm{j}}=v(\bm{x}_{\bm{j}})$ and $w_{\bm{j}}=w(\bm{x}_{\bm{j}})$ where $\bm{j}\in\mathcal{J}_{\bm{N}}$.

The $L^2$-orthogonal projection $P_{\bm N}:L^2(\Omega)\to X_{\bm N}$ is defined by
\begin{equation*}
    (P_{\bm N}v)(\bm x)
    =\sum_{\bm k\in\mathcal T_{\bm N}}
    \widehat v_{\bm k}e_{\bm k}(\bm x),
    \qquad
    \widehat v_{\bm k}
    =\frac{1}{|\Omega|}
    \int_\Omega v(\bm x)\overline{e_{\bm k}(\bm x)}\,\mathrm d\bm x.
\end{equation*}
For a grid function $v\in Y_{\bm N}$, the Fourier interpolation operator $I_{\bm N}:Y_{\bm N}\to X_{\bm N}$ is defined by
\begin{equation*}
    (I_{\bm N}v)(\bm x)
    =\sum_{\bm k\in\mathcal T_{\bm N}}
    \widetilde v_{\bm k}e_{\bm k}(\bm x),
    \qquad
    \widetilde v_{\bm k}
    =\frac{1}{N_xN_y}
    \sum_{\bm j\in\mathcal J_{\bm N}}
    v_{\bm j}\overline{e_{\bm k}(\bm x_{\bm j})}.
\end{equation*}
For a continuous periodic function $v$, we also use $I_{\bm N}v$ to denote the Fourier interpolant determined by its grid values.
The Fourier pseudospectral approximation $\Delta_h:Y_{\bm{N}}\to Y_{\bm{N}}$ of the Laplacian $\Delta$ is defined by
\begin{equation*}
%   \label{eq:discrete-laplacian}
  \begin{aligned}
    (\Delta_hv)_{\bm{j}}
    \coloneqq(\Delta I_{\bm{N}}v)(\bm{x}_{\bm{j}})
    =-\sum_{\bm{k}\in\mathcal{T}_{\bm{N}}}
      \xi_{\bm{k}}\widetilde{v}_{\bm{k}}
      e_{\bm{k}}(\bm{x}_{\bm{j}}),\quad \bm j \in \mathcal J_{\bm N}.
  \end{aligned}
\end{equation*}
This operator can be evaluated efficiently using the fast Fourier transform (FFT) and its inverse.

Let $\psi_h(t)=(\psi_{\bm j}(t))_{\bm j\in\mathcal J_{\bm N}}\in Y_{\bm N}$ approximate the grid values of $\psi(\bm x,t)$.
We denote the grid values of the potential and pump profile by
\begin{equation*}
    V_h=\bigl(V(\bm x_{\bm j})\bigr)_{\bm j\in\mathcal J_{\bm N}},
    \qquad
    G_h=\bigl(G(\bm x_{\bm j})\bigr)_{\bm j\in\mathcal J_{\bm N}}.
\end{equation*}
Approximating the Laplacian $\Delta$ by $\Delta_h$ and evaluating the remaining terms at the grid points yields the spatially semidiscrete system for \eqref{eq:cgpe-truncated}:
\begin{subequations}
  \label{eq:semidiscrete-cgpe}
  \begin{empheq}[left=\empheqlbrace]{align}
    &i\frac{\mathrm{d}}{\mathrm{d}t}\psi_h(t)
    =-\frac{1}{2}\Delta_h\psi_h(t)
      +(V_h+\beta|\psi_h(t)|^2)\psi_h(t)
      +i(G_h-\sigma|\psi_h(t)|^2)\psi_h(t),\quad t\geq0,
      \label{eq:semidiscrete-cgpe-evolution}\\
    &\psi_h(0)=\psi_{0,h}.
      \label{eq:semidiscrete-cgpe-initial}
  \end{empheq}
\end{subequations}
where
$\psi_{0,h}=(\psi_0(\bm{x}_{\bm{j}}))_{\bm{j}\in\mathcal{J}_{\bm{N}}}$.
Here all products and absolute values are taken componentwise. 
The semidiscrete system \eqref{eq:semidiscrete-cgpe} provides a common starting point for the three time discretizations considered below.

\begin{remark}[Finite-difference discretization]
\label{rem:finite-difference}
The Laplacian in \eqref{eq:cgpe-truncated} can also be discretized by the centered finite-difference operator, for which we retain the notation $\Delta_h$:
\begin{equation*}
    (\Delta_hv)_{j,k}
    =\frac{v_{j+1,k}-2v_{j,k}+v_{j-1,k}}{h_x^2}
    +\frac{v_{j,k+1}-2v_{j,k}+v_{j,k-1}}{h_y^2},
    \qquad
    (j,k)\in\mathcal J_{\bm N}.
\end{equation*}
The indices are interpreted periodically, with $v_{j+N_x,k}=v_{j,k}$ and $v_{j,k+N_y}=v_{j,k}$.
This choice yields a finite-difference semidiscretization in the same form as \eqref{eq:semidiscrete-cgpe}.
Both discrete Laplacians are self-adjoint and negative semidefinite with respect to $(\cdot,\cdot)_h$.
Unless otherwise stated, $\Delta_h$ denotes the Fourier pseudospectral Laplacian in the following sections.
\end{remark}

\subsection{Properties of the semidiscrete system}
\label{subsec:semidiscrete-properties}

\paragraph{Mass and energy evolution}
For a grid function $\psi_h=(\psi_{\bm j})_{\bm j\in\mathcal J_{\bm N}}\in Y_{\bm N}$, we define the discrete counterparts of the mass \eqref{eq:mass} and energy \eqref{eq:energy} by
\begin{equation}
    \label{eq:discrete-mass}
    M_h(\psi_h)
    =\|\psi_h\|_h^2
    =h_xh_y\sum_{\bm j\in\mathcal J_{\bm N}}|\psi_{\bm j}|^2
\end{equation}
and
\begin{equation}
    \label{eq:discrete-energy}
    E_h(\psi_h)
    =-\frac12(\Delta_h\psi_h,\psi_h)_h
    +h_xh_y\sum_{\bm j\in\mathcal J_{\bm N}}
    \left[
        V(\bm x_{\bm j})|\psi_{\bm j}|^2
        +\frac{\beta}{2}|\psi_{\bm j}|^4
    \right],
\end{equation}
respectively.
We also define the discrete pump--decay functional by
\begin{equation}
    \label{eq:discrete-gain-loss-functional}
    \mathcal P_h(\psi_h)
    =h_xh_y\sum_{\bm j\in\mathcal J_{\bm N}}
    \bigl(G(\bm x_{\bm j})-\sigma|\psi_{\bm j}|^2\bigr)|\psi_{\bm j}|^2.
\end{equation}
Using the self-adjointness of $\Delta_h$, differentiation along solutions of \eqref{eq:semidiscrete-cgpe-evolution} gives
\begin{equation}
    \label{eq:discrete mass evolution law}
    \frac{\mathrm d}{\mathrm dt}M_h(\psi_h(t))
    =2\mathcal P_h(\psi_h(t))
\end{equation}
and
\begin{equation*}
    \frac{\mathrm d}{\mathrm dt}E_h(\psi_h(t))
    =2\operatorname{Re}
    \Big(
        -\frac12\Delta_h\psi_h+(V_h+\beta|\psi_h|^2)\psi_h,
        (G_h-\sigma|\psi_h|^2)\psi_h
    \Big)_h.
\end{equation*}
Thus, the semidiscrete system conserves both mass and energy when $G_h\equiv0$ and $\sigma=0$.
In the presence of pump or decay, neither quantity is generally conserved.

\paragraph{Discrete stationary states}
A stationary solution of \eqref{eq:semidiscrete-cgpe-evolution} takes the form $\psi_h(t)=e^{-i\mu_h t}\phi_h$, where $\mu_h\in\mathbb R$ is the discrete chemical potential and $\phi_h\in Y_{\bm N}$ is a time-independent grid function.
Substitution into \eqref{eq:semidiscrete-cgpe-evolution} yields
\begin{equation}
    \label{eq:discrete-stationary-state}
    \mu_h\phi_h
    =-\frac12\Delta_h\phi_h
    +(V_h+\beta|\phi_h|^2)\phi_h
    +i(G_h-\sigma|\phi_h|^2)\phi_h.
\end{equation}
We call $\phi_h$ a discrete stationary state.
Since $\mu_h$ is real, the density $|\psi_h(t)|^2=|\phi_h|^2$ and the discrete mass are independent of time.
The semidiscrete mass evolution law therefore gives the discrete pump--decay balance
\begin{equation}
    \label{eq:discrete-stationary-balance}
    \mathcal P_h(\phi_h)
    =h_xh_y\sum_{\bm j\in\mathcal J_{\bm N}}
    \bigl(G(\bm x_{\bm j})-\sigma|\phi_{\bm j}|^2\bigr)|\phi_{\bm j}|^2
    =0.
\end{equation}
This is a necessary condition for a discrete stationary state.

\subsection{Fourier approximation estimates}
\label{subsec:error-preliminaries}

For $s\ge0$, we define the periodic Sobolev space \cite{ref28} by
\begin{equation*}
    H_{\mathrm{per}}^s(\Omega)
    =\Big\{v\in L^2(\Omega)~:~
    |\Omega|\sum_{\bm k\in\mathbb Z^2}
    (1+\xi_{\bm k})^s|\widehat v_{\bm k}|^2<\infty\Big\},
\end{equation*}
equipped with the norm
\begin{equation*}
    \|v\|_{H_{\mathrm{per}}^s}^2
    =|\Omega|\sum_{\bm k\in\mathbb Z^2}
    (1+\xi_{\bm k})^s|\widehat v_{\bm k}|^2,
    \qquad 
    \widehat v_{\bm k}
    =\frac{1}{|\Omega|}
    \int_\Omega v(\bm x)\overline{e_{\bm k}(\bm x)}\,\mathrm d\bm x.
\end{equation*}
In particular, $H_{\mathrm{per}}^0(\Omega)=L^2(\Omega)$.
We next collect the standard Fourier approximation estimates for the subsequent error analysis; see \cite[Theorems~1.1--1.2]{ref43} and \cite[Section~2.2]{ref28}.

\begin{lemma}
\label{lem:fourier-estimates}
Let $h=\max\{h_x,h_y\}$ and assume $\kappa^{-1}\le h_x/h_y\le\kappa$ for a fixed constant $\kappa\ge1$.
For any $m\ge2$, $0\le s\le m$, and $v\in H_{\mathrm{per}}^m(\Omega)$, we have
\begin{equation}
    \label{eq:fourier-approximation}
    \|v-P_{\bm N}v\|_{H_{\mathrm{per}}^s}
    +\|v-I_{\bm N}v\|_{H_{\mathrm{per}}^s}
    +\|(I_{\bm N}-P_{\bm N})v\|_{H_{\mathrm{per}}^s}
    \le C h^{m-s}\|v\|_{H_{\mathrm{per}}^m}.
\end{equation}
Here $C>0$ depends only on $m$, $s$, $\Omega$, and $\kappa$, but is independent of $N_x$, $N_y$, and $v$.
\end{lemma}

\section{Time discretizations and fully discrete schemes}
\label{sec:time-discretization}
In this section, we consider time-splitting, Crank--Nicolson, and exponential wave integrator methods for the semidiscrete system \eqref{eq:semidiscrete-cgpe}.
Let $\tau>0$ denote the time step size and set $t_l=l\tau$ for $l=0,1,\ldots$.
We denote the numerical approximation to $\psi_h(t_l)$ by $\psi_h^l\in Y_{\bm N}$ and take $\psi_h^0=\psi_{0,h}$.
The corresponding Fourier interpolant $I_{\bm N}\psi_h^l\in X_{\bm N}$ approximates $\psi(\cdot,t_l)$ on $\Omega$ and will be used in the fully discrete error analysis.

\subsection{Time-splitting method}
\label{sec:splitting}
Time-splitting methods approximate the evolution of a system by composing the solution flows of simpler subproblems \cite{ref26}.
We split the spatially semidiscrete system \eqref{eq:semidiscrete-cgpe} into a linear kinetic subproblem and a pointwise subproblem containing the potential, nonlinear interaction, pumping, and decay terms.
Both subproblems admit exact solutions, and we compose their flows to construct a second-order time-splitting scheme.

\subsubsection{Fully discrete scheme}
\label{subsec:splitting-scheme}

\paragraph{Operator splitting}
For $v\in Y_{\bm N}$, we define
\begin{equation*}
    \mathcal A_hv=\frac{i}{2}\Delta_hv,
    \qquad
    \mathcal B_h(v)=-i(V_h+\beta|v|^2)v+(G_h-\sigma|v|^2)v,
\end{equation*}
where products and absolute values are taken componentwise.
Then \eqref{eq:semidiscrete-cgpe-evolution} becomes
\begin{equation}
    \label{eq:cgpe_rewrite_for_split}
    \frac{\mathrm d}{\mathrm dt}\psi_h(t)
    =\mathcal A_h\psi_h(t)+\mathcal B_h(\psi_h(t)).
\end{equation}
Following Sierra et al.~\cite{ref12}, we consider the following two subproblems.

The linear subproblem
\begin{equation}
    \label{eq:splitting-linear}
    \frac{\mathrm d}{\mathrm dt}\psi_h(t)
    =\mathcal A_h\psi_h(t),\qquad \psi_h(0)=v_0\in Y_{\bm N}
\end{equation}
has the solution $\psi_h(t)=e^{t\mathcal A_h}v_0$.
Since $\mathcal A_h$ is diagonal in the Fourier basis, its exponential can be applied using FFTs.

For the pointwise subproblem
\begin{equation}
    \label{eq:splitting-nonlinear}
    \frac{\mathrm d}{\mathrm dt}\psi_h(t)
    =\mathcal B_h(\psi_h(t)),
    \qquad \psi_h(0)=u_0\in Y_{\bm N},
\end{equation}
the density $\rho_{\bm j}(t)=|\psi_{\bm j}(t)|^2$ satisfies
\begin{equation*}
    \frac{\mathrm d}{\mathrm dt}\rho_{\bm j}(t)
    =2\bigl(G(\bm x_{\bm j})-\sigma\rho_{\bm j}(t)\bigr)\rho_{\bm j}(t),
    \qquad
    \rho_{\bm j}(0)=|u_{0,\bm j}|^2.
\end{equation*}
Its exact solution is
\begin{equation*}
    \rho_{\bm j}(t)
    =\frac{|u_{0,\bm j}|^2e^{2G(\bm x_{\bm j})t}}
    {1+\sigma|u_{0,\bm j}|^2\lambda(G(\bm x_{\bm j}),t)},\qquad \text{with}\quad\lambda(g,t)=
    \begin{cases}
        \displaystyle\frac{e^{2gt}-1}{g}, & g\ne0,\\[2mm]
        2t, & g=0.
    \end{cases}
\end{equation*}
To express the time integral of the density, for $\gamma\ge0$, we define
\begin{equation*}
    \theta(g,\gamma,t)=
    \begin{cases}
        \displaystyle\frac{1}{2\sigma}\ln\bigl(1+\sigma\gamma\lambda(g,t)\bigr),
        & \sigma>0,\\[2mm]
        \displaystyle\frac{\gamma}{2}\lambda(g,t),
        & \sigma=0.
    \end{cases}
\end{equation*}
A direct calculation gives $\int_0^t\rho_{\bm j}(s)\,\mathrm ds=\theta(G(\bm x_{\bm j}),|u_{0,\bm j}|^2,t)$.
Consequently, we have
\begin{equation*}
    \begin{aligned}
        \psi_{\bm{j}}(t)
        =
        \frac{e^{G(\bm{x}_{\bm{j}})t}}
        {\sqrt{1+\sigma|u_{0,\bm{j}}|^2
        \lambda(G(\bm{x}_{\bm{j}}),t)}}
        \exp\left(
            -i\left[
                V(\bm{x}_{\bm{j}})t
                +\beta\theta\bigl(
                    G(\bm{x}_{\bm{j}}),|u_{0,\bm{j}}|^2,t
                \bigr)
            \right]
        \right)u_{0,\bm{j}},\quad \bm{j} \in \mathcal{J}_{\bm{N}}.
    \end{aligned}
\end{equation*}
We denote the exact solution map of \eqref{eq:splitting-nonlinear} on $Y_{\bm N}$ by $\Phi_{\mathcal B_h}^t$, so that $\psi_h(t)=\Phi_{\mathcal B_h}^t(u_0)$.

\paragraph{Fully discrete scheme}
To obtain a second-order time discretization, we compose the exact flows of \eqref{eq:splitting-linear} and \eqref{eq:splitting-nonlinear} using the Strang splitting \cite{ref18,ref26,ref30}.
The resulting one-step update is
\begin{equation*}
    \psi_h^{l+1} = S^\tau_h(\psi_h^l) \coloneq
    e^{\tau\mathcal A_h/2}\Phi_{\mathcal B_h}^{\tau}
    \bigl(e^{\tau\mathcal A_h/2}\psi_h^l\bigr).
\end{equation*}
This composition consists of a linear half-step, a pointwise full step, and a second linear half-step.

Let $\psi_h^{(s)}=(\psi_{\bm j}^{(s)})_{\bm j\in\mathcal J_{\bm N}}\in Y_{\bm N}$, $s=1,2$, denote the grid functions after the first linear half-step and the pointwise full step, respectively.
The \textbf{second-order time-splitting Fourier pseudospectral scheme (TSFP)} for \eqref{eq:semidiscrete-cgpe} reads
\begin{subequations}
\label{eq:tsfp2-scheme}
\begin{align}
    \psi_{\bm{j}}^{(1)}
    &=
    \sum_{\bm{k}\in\mathcal{T}_{\bm{N}}}
    e^{-i\tau\xi_{\bm{k}}/4}
    \widetilde{\psi}_{\bm{k}}^{\,l}
    e_{\bm{k}}(\bm{x}_{\bm{j}}),
    \label{eq:tsfp2-first-half}\\
    \psi_{\bm{j}}^{(2)}
    &=
    \frac{e^{G(\bm{x}_{\bm{j}})\tau}}
    {\sqrt{1+\sigma\big|\psi_{\bm{j}}^{(1)}\big|^2
    \lambda(G(\bm{x}_{\bm{j}}),\tau)}}\notag\\
    &\quad\times
    \exp\left(
        -i\left[
            V(\bm{x}_{\bm{j}})\tau
            +\beta\theta\bigl(
                G(\bm{x}_{\bm{j}}),
                \big|\psi_{\bm{j}}^{(1)}\big|^2,\tau
            \bigr)
        \right]
    \right)\psi_{\bm{j}}^{(1)},
    \label{eq:tsfp2-nonlinear}\\
    \psi_{\bm{j}}^{l+1}
    &=
    \sum_{\bm{k}\in\mathcal{T}_{\bm{N}}}
    e^{-i\tau\xi_{\bm{k}}/4}
    \widetilde{\psi}_{\bm{k}}^{(2)}
    e_{\bm{k}}(\bm{x}_{\bm{j}}),\quad \bm{j}\in\mathcal{J}_{\bm{N}}.
    \label{eq:tsfp2-second-half}
\end{align}
\end{subequations}
Here $\widetilde{\psi}_{\bm{k}}^{\,l}$ and $\widetilde{\psi}_{\bm{k}}^{(2)}$ are the discrete Fourier coefficients of $\psi_h^l$ and $\psi_h^{(2)}$, respectively.
TSFP is explicit and can be implemented efficiently using FFTs and pointwise updates.
The kinetic half-steps preserve discrete mass, and the exact pointwise subflow gives
\begin{equation*}
    M_h(\psi_h^{l+1})-M_h(\psi_h^l)
    =2\int_0^\tau
    \mathcal P_h\bigl(\Phi_{\mathcal B_h}^{s}(\psi_h^{(1)})\bigr)
    \,\mathrm ds.
\end{equation*}
The approximation to the full mass evolution \eqref{eq:discrete mass evolution law} remains subject to splitting error.
For discrete stationary initial data, pump--decay balance need not hold along the splitting stages, and TSFP does not generally preserve the stationary density profile or pump--decay balance.

\subsubsection{Error estimate}
\label{subsec:splitting-convergence}
\begin{theorem}[Error estimate of TSFP]
\label{thm:tsfp-error}
Let $T>0$ and $m\ge4$.
Assume that $\psi_0,V,G\in H_{\mathrm{per}}^m(\Omega)$ and that \eqref{eq:cgpe-truncated} admits an exact solution $\psi(\bm x,t)\in L^\infty(0,T;H_{\mathrm{per}}^m(\Omega))$.
Let $\psi_h^l$ be generated by the TSFP scheme \eqref{eq:tsfp2-scheme} with $\psi_h^0=\psi_{0,h}$.
Set $h=\max\{h_x,h_y\}$ and assume $\kappa^{-1}\le h_x/h_y\le\kappa$ for a fixed constant $\kappa\ge1$.
There exists a constant $C>0$ such that, for sufficiently small $\tau$ and $h$,
\begin{equation}
    \label{eq:tsfp-error}
    \max_{0\le l\tau\le T}
    \left\|
        (I_{\bm N}\psi_h^l)(\bm x)-\psi(\bm x,t_l)
    \right\|_{L^2}
    \le C\bigl(\tau^2+h^m\bigr).
\end{equation}
The constant $C$ may depend on $m,T,\Omega,\kappa,\beta,\sigma$, $\psi_0,V,G$, and $\psi$, but is independent of $\tau,h_x,h_y$, and $l$.
\end{theorem}

\begin{proof}
    We outline the main steps of the proof, based on one-step defect estimates, stability, and a bootstrap argument.
For $u \in C(\Omega)$, we denote its grid values by $u_h=(u(\bm x_{\bm j}))_{\bm j\in\mathcal J_{\bm N}}$.
We define the error $e^l$ for $l\tau\le T$ and the one-step defect $d^{l+1}$ for $(l+1)\tau\le T$ by
\begin{equation*}
    e^l = I_{\bm N}\psi_h^l-P_{\bm N}\psi(\bm x,t_l),\qquad
        d^{l+1} = P_{\bm N}\psi(\bm x,t_{l+1})-I_{\bm N}S_h^\tau\!\left(\bigl(P_{\bm N}\psi(\bm x,t_l)\bigr)_h\right).
\end{equation*}
The error then satisfies
\begin{equation}
    \label{eq:tsfp-error-recursion}
    e^{l+1}=I_{\bm N}S_h^\tau(\psi_h^l)-I_{\bm N}S_h^\tau\!\left(\bigl(P_{\bm N}\psi(\bm x,t_l)\bigr)_h\right)-d^{l+1}.
\end{equation}

\begin{enumerate}
    \item[\textup{(i)}] \textit{One-step defect estimates.}
Let $S^\tau$ denote the Strang splitting operator for \eqref{eq:cgpe-truncated} and set $v=\psi(\bm x,t_l)$.
The one-step defect decomposes as
\begin{equation*}
    d^{l+1}=\underbrace{P_{\bm N}\bigl[\psi(\bm x,t_{l+1})-S^\tau(v)\bigr]}_{\text{temporal defect}}+\underbrace{P_{\bm N}S^\tau(v)-I_{\bm N}S_h^\tau\!\left((P_{\bm N}v)_h\right)}_{\text{spatial defect}}.
\end{equation*}
Keeping the propagator of the linear subproblem unexpanded, a Lie--Duhamel expansion in the nonlinear contribution and quadrature estimates yield
\begin{equation*}
    \|\psi(\bm x,t_{l+1})-S^\tau(v)\|_{L^2}\le C\tau^3,\qquad
    \|\psi(\bm x,t_{l+1})-S^\tau(v)\|_{H_{\mathrm{per}}^2}\le C\tau^2.
\end{equation*}
The required commutator bounds follow from the assumed $H_{\mathrm{per}}^4$ regularity.
For the spatial defect, we separate the identity part of the pointwise flow; the remaining increment has size and local Lipschitz bounds of order $O(\tau)$.
The Fourier approximation estimates \eqref{eq:fourier-approximation}, the commutation of $P_{\bm N}$ with the linear propagation, and the discrete Parseval identity then yield
\begin{equation*}
    \left\|P_{\bm N}S^\tau(v)-I_{\bm N}S_h^\tau\!\left((P_{\bm N}v)_h\right)\right\|_{H_{\mathrm{per}}^s}
    \le C\tau h^{m-s},\qquad s=0,2.
\end{equation*}
Combining these estimates gives
\begin{equation}
    \label{eq:tsfp-defect-bounds}
    \|d^{l+1}\|_{L^2}\le C\bigl(\tau^3+\tau h^m\bigr),\qquad
    \|d^{l+1}\|_{H_{\mathrm{per}}^2}\le C\bigl(\tau^2+\tau h^{m-2}\bigr),
\end{equation}
uniformly for $(l+1)\tau\le T$.

    \item[\textup{(ii)}] \textit{Stability and uniform bounds.}
To establish uniform $H_{\mathrm{per}}^2$ bounds by a bootstrap argument, we set $M=1+\sup_{0\le t\le T}\|\psi(\bm x,t)\|_{H_{\mathrm{per}}^2}$.
For $v,w\in X_{\bm N}$ satisfying $\|v\|_{H_{\mathrm{per}}^2},\|w\|_{H_{\mathrm{per}}^2}\le M$, the isometry of the linear propagation and the $O(\tau)$ local Lipschitz bounds for the pointwise flow increment yield, for sufficiently small $\tau$,
\begin{equation}
    \label{eq:tsfp-stability}
    \left\|I_{\bm N}S_h^\tau(v_h)-I_{\bm N}S_h^\tau(w_h)\right\|_{H_{\mathrm{per}}^s}
    \le (1+C\tau)\|v-w\|_{H_{\mathrm{per}}^s},\qquad s=0,2.
\end{equation}
Suppose that $\|e^j\|_{H_{\mathrm{per}}^2}\le1$ for $0\le j\le l$, so that both $I_{\bm N}\psi_h^j$ and $P_{\bm N}\psi(\bm x,t_j)$ have $H_{\mathrm{per}}^2$-norm at most $M$.
Applying \eqref{eq:tsfp-stability} to \eqref{eq:tsfp-error-recursion} and using \eqref{eq:tsfp-defect-bounds}, we obtain
\begin{equation*}
    \|e^{j+1}\|_{H_{\mathrm{per}}^2}
    \le (1+C\tau)\|e^j\|_{H_{\mathrm{per}}^2}+C\bigl(\tau^2+\tau h^{m-2}\bigr),\qquad 0\le j\le l.
\end{equation*}
Together with the initial estimate $\|e^0\|_{H_{\mathrm{per}}^2}=\|(I_{\bm N}-P_{\bm N})\psi_0\|_{H_{\mathrm{per}}^2}\le Ch^{m-2}$, this recursion gives
\begin{equation}
    \label{eq:tsfp-H2-bound}
    \|e^{l+1}\|_{H_{\mathrm{per}}^2}\le C\bigl(\tau+h^{m-2}\bigr).
\end{equation}
For sufficiently small $\tau$ and $h$, both the initial error and the right-hand side of \eqref{eq:tsfp-H2-bound} are at most $1/2$.
This closes the bootstrap argument and establishes $\|I_{\bm N}\psi_h^l\|_{H_{\mathrm{per}}^2}\le M$ for all $l\tau\le T$.

    \item[\textup{(iii)}] \textit{Global $L^2$ error estimate.}
The uniform $H_{\mathrm{per}}^2$ bounds established above allow us to apply \eqref{eq:tsfp-stability} with $s=0$ at every time step.
Combining this estimate with \eqref{eq:tsfp-error-recursion} and \eqref{eq:tsfp-defect-bounds} gives
\begin{equation*}
    \|e^{l+1}\|_{L^2}
    \le (1+C\tau)\|e^l\|_{L^2}+C\bigl(\tau^3+\tau h^m\bigr).
\end{equation*}
Since $\|e^0\|_{L^2}=\|(I_{\bm N}-P_{\bm N})\psi_0\|_{L^2}\le Ch^m$, the discrete Gronwall inequality yields $\|e^l\|_{L^2}\le C(\tau^2+h^m)$ for all $l\tau\le T$.
Adding the Fourier projection error and using \eqref{eq:fourier-approximation}, we obtain
\begin{equation*}
    \begin{aligned}
        \left\|(I_{\bm N}\psi_h^l)(\bm x)-\psi(\bm x,t_l)\right\|_{L^2}
        &\le \|e^l\|_{L^2}+\|P_{\bm N}\psi(\bm x,t_l)-\psi(\bm x,t_l)\|_{L^2}\\
        &\le C\bigl(\tau^2+h^m\bigr),\qquad l\tau\le T.
    \end{aligned}
\end{equation*}
This proves \eqref{eq:tsfp-error}.
\end{enumerate}
\end{proof}

\subsection{Crank--Nicolson method}
\label{sec:cn}
The Crank--Nicolson method is an implicit time discretization based on centered differences and averaging over two consecutive time levels \cite{ref31,ref32}.
We construct a Crank--Nicolson Fourier pseudospectral scheme for \eqref{eq:semidiscrete-cgpe} and describe its implementation by fixed-point iteration.

\subsubsection{Fully discrete scheme}
\label{subsec:cn-scheme}
For $l=0,1,\ldots$, we denote
\begin{equation*}
    \delta^{+}_t \psi_h^l = \frac{\psi_h^{l+1} - \psi_h^l}{\tau},
        \qquad
        \psi_h^{l+1/2}
        =\frac{\psi_h^{l+1}+\psi_h^l}{2},
        \qquad
        \rho_h^{l+1/2}
        =\frac{|\psi_h^{l+1}|^2 + |\psi_h^l|^2}{2}.
\end{equation*}
\textit{The Crank--Nicolson Fourier pseudospectral scheme (CNFP)} for
\eqref{eq:semidiscrete-cgpe} is given by
\begin{equation}
\label{eq:cn-fully-discrete}
\begin{aligned}
    i\delta^{+}_t \psi_h^l
    =-\frac12\Delta_h\psi_h^{l+1/2}
      +(V_h+iG_h)\psi_h^{l+1/2}+(\beta-i\sigma)\rho_h^{l+1/2}
      \psi_h^{l+1/2}.
\end{aligned}
\end{equation}
Here, all products and absolute values of grid functions are taken componentwise. 
For a fixed spatial grid and a given $\psi_h^l$, the implicit function theorem gives a locally unique solution $\psi_h^{l+1}$ near $\psi_h^l$ for sufficiently small $\tau>0$, and we select this branch.

If $\psi_h^l=0$, we set $\psi_h^{l+1}=0$, which satisfies \eqref{eq:cn-fully-discrete}.
For $\psi_h^l\ne0$, we solve the nonlinear system by fixed-point iteration, starting from $u_h^{(0)}=\psi_h^l$.
Given $u_h^{(k)}$, the next iterate $u_h^{(k+1)}\in Y_{\bm N}$ is obtained from the linear system
\begin{equation}
    \label{eq:cn-picard}
    \begin{aligned}
        i\frac{u_h^{(k+1)}-\psi_h^l}{\tau}
        &=-\frac12\Delta_h
        \frac{u_h^{(k+1)}+\psi_h^l}{2}
        +(V_h+iG_h)\frac{u_h^{(k+1)}+\psi_h^l}{2}\\
        &\quad+(\beta-i\sigma)
        \frac{|u_h^{(k)}|^2+|\psi_h^l|^2}{2}
        \frac{u_h^{(k+1)}+\psi_h^l}{2}.
    \end{aligned}
\end{equation}
We terminate the iteration when
\begin{equation}
    \label{eq:cn-stopping}
    \|u_h^{(k+1)}-u_h^{(k)}\|_h
    <\varepsilon \|u_h^{(k+1)}\|_h,
\end{equation}
where $\varepsilon>0$ is a prescribed tolerance.
We then accept $\psi_h^{l+1}=u_h^{(k+1)}$.

Assume that \eqref{eq:cn-fully-discrete} is solved exactly.
Taking its discrete inner product with $\psi_h^{l+1/2}$ and then taking the imaginary part gives
\begin{equation*}
    \begin{aligned}
        \frac{M_h(\psi_h^{l+1})-M_h(\psi_h^l)}{\tau}
        =2h_xh_y\sum_{\bm j\in\mathcal J_{\bm N}}
        \bigl(G(\bm x_{\bm j})-\sigma\rho_{\bm j}^{l+1/2}\bigr)
        |\psi_{\bm j}^{l+1/2}|^2.
    \end{aligned}
\end{equation*}
This identity gives a second-order approximation to the discrete mass evolution law \eqref{eq:discrete mass evolution law} at $t_{l+1/2}=t_l+\tau/2$.
The following result shows that the CNFP \eqref{eq:cn-fully-discrete} preserves discrete stationary states.
\begin{theorem}[Preservation of discrete stationary states]
\label{thm:cn-stationary-preservation}
Let $\phi_h$ be a discrete stationary state with chemical potential $\mu_h\in\mathbb R$.
For sufficiently small $\tau>0$, the locally unique solution of CNFP \eqref{eq:cn-fully-discrete} with $\psi_h^l=\phi_h$ is
\begin{equation}
    \label{eq:cn-stationary-update}
    \psi_h^{l+1}=z_\tau\phi_h,
    \qquad
    z_\tau=\frac{1-i\tau\mu_h/2}{1+i\tau\mu_h/2}.
\end{equation}
The updated value is a discrete stationary state with the same chemical potential, and
\begin{equation}
    \label{eq:cn-stationary-balance}
    |\psi_h^{l+1}|^2=|\phi_h|^2,
    \qquad
    \mathcal P_h(\psi_h^{l+1})=\mathcal P_h(\phi_h)=0.
\end{equation}
\end{theorem}

\begin{proof}
Set $\psi_h^{l+1}=z_\tau\phi_h$.
Since $|z_\tau|=1$, we have
\begin{equation*}
    \rho_h^{l+1/2}=|\phi_h|^2,
    \qquad
    \psi_h^{l+1/2}=\frac{z_\tau+1}{2}\phi_h.
\end{equation*}
The definition of $z_\tau$ and the stationary-state equation \eqref{eq:discrete-stationary-state} give
\begin{equation*}
        i\frac{z_\tau-1}{\tau}\phi_h
        =\frac{z_\tau+1}{2}\mu_h\phi_h=\frac{z_\tau+1}{2}
        \left[
            -\frac12\Delta_h\phi_h
            +(V_h+iG_h)\phi_h
            +(\beta-i\sigma)|\phi_h|^2\phi_h
        \right].
\end{equation*}
Thus, $\psi_h^{l+1}$ satisfies \eqref{eq:cn-fully-discrete}.
Since $z_\tau\phi_h\to\phi_h$ as $\tau\to0$, the local uniqueness result stated above identifies this candidate as the unique solution near $\phi_h$.
Moreover,
\begin{equation*}
    z_\tau
    =e^{-2i\arctan(\tau\mu_h/2)}
    =e^{-i\mu_h\tau+i\mathcal O(\tau^3)}.
\end{equation*}
Multiplication by $z_\tau$ leaves \eqref{eq:discrete-stationary-state} invariant, so $\psi_h^{l+1}$ is a discrete stationary state with chemical potential $\mu_h$.
The identities in \eqref{eq:cn-stationary-balance} follow from $|z_\tau|=1$ and the dependence of $\mathcal P_h$ only on the density. This completes the proof.
\end{proof}

\begin{remark}
For a nonzero discrete stationary state $\phi_h$, initializing $\psi_h^l=u_h^{(0)}=\phi_h$ gives $u_h^{(1)}=z_\tau\phi_h$ for sufficiently small $\tau$.
Since $|u_h^{(1)}|^2=|\phi_h|^2$, the next iteration repeats the same linear system, yielding $u_h^{(2)}=u_h^{(1)}$.
Thus, with exact linear solves, the CNFP solution is obtained at the first iteration, and the stopping criterion \eqref{eq:cn-stopping} is satisfied after at most two iterations.
\end{remark}

\subsubsection{Error estimate}
\label{subsec:cn-convergence}
\begin{theorem}[Error estimate of CNFP]
\label{thm:cn-error}
Let $T>0$ and $m\ge6$.
Assume that $\psi_0,V,G\in H_{\mathrm{per}}^m(\Omega)$ and that \eqref{eq:cgpe-truncated} admits an exact solution $\psi(\bm x,t)\in L^\infty(0,T;H_{\mathrm{per}}^m(\Omega))$.
Let $\psi_h^l$ be generated by the CNFP scheme \eqref{eq:cn-fully-discrete} with $\psi_h^0=\psi_{0,h}$, taking the locally unique solution near $\psi_h^l$ at each time step and assuming that the nonlinear equations are solved exactly.
Set $h=\max\{h_x,h_y\}$ and assume $\kappa^{-1}\le h_x/h_y\le\kappa$ for a fixed constant $\kappa\ge1$.
There exists a constant $C>0$ such that, for sufficiently small $\tau$ and $h$, the numerical solution $\psi_h^l$ is well-defined for all $l\tau\le T$ and satisfies
\begin{equation}
    \label{eq:cn-error}
    \max_{0\le l\tau\le T}
    \left\|
        (I_{\bm N}\psi_h^l)(\bm x)-\psi(\bm x,t_l)
    \right\|_{L^2}
    \le C\bigl(\tau^2+h^m\bigr).
\end{equation}
The constant $C$ may depend on $m,T,\Omega,\kappa,\beta,\sigma$, $\psi_0,V,G$, and $\psi$, but is independent of $\tau,h_x,h_y$, and $l$.
\end{theorem}

\begin{proof}
    We outline the main steps of the proof, based on consistency estimates, local solvability, stability, and a bootstrap argument.
We define $e^l=I_{\bm N}\psi_h^l-P_{\bm N}\psi(\bm x,t_l)$ for $l\tau\le T$.

\begin{enumerate}
       \item[\textup{(i)}] \textit{Consistency estimates.}
Using the properties of the interpolation operator $I_{\bm N}$, we rewrite \eqref{eq:cn-fully-discrete} as
\begin{equation}
    \label{eq:cn-interpolated-scheme}
    \begin{aligned}
        i\frac{I_{\bm N}\psi_h^{l+1}-I_{\bm N}\psi_h^l}{\tau}
        ={}&-\frac12\Delta\frac{I_{\bm N}\psi_h^{l+1}+I_{\bm N}\psi_h^l}{2}
        +I_{\bm N}\!\Big[
            (V+iG)\frac{I_{\bm N}\psi_h^{l+1}+I_{\bm N}\psi_h^l}{2}
        \Big]\\
        &+(\beta-i\sigma)I_{\bm N}\!\Big[
            \frac{|I_{\bm N}\psi_h^{l+1}|^2+|I_{\bm N}\psi_h^l|^2}{2}
            \frac{I_{\bm N}\psi_h^{l+1}+I_{\bm N}\psi_h^l}{2}
        \Big],
    \end{aligned}
\end{equation}
where we have used $I_{\bm N}(\Delta_h\psi_h^{l+1/2})=\Delta(I_{\bm N}\psi_h^{l+1/2})$.
We define the residual $\eta^{l+1}$ by
\begin{equation}
    \label{eq:cn-residual}
    \begin{aligned}
        \eta^{l+1}
        ={}&i\frac{P_{\bm N}\psi(\bm x,t_{l+1})-P_{\bm N}\psi(\bm x,t_l)}{\tau}+\frac12\Delta \frac{P_{\bm N}\psi(\bm x,t_{l+1})+P_{\bm N}\psi(\bm x,t_l)}{2}\\
        &-I_{\bm N}\!\Big[
            (V+iG)\frac{P_{\bm N}\psi(\bm x,t_{l+1})+P_{\bm N}\psi(\bm x,t_l)}{2}
        \Big]\\
        &-(\beta-i\sigma)I_{\bm N}\!\Big[
            \frac{|P_{\bm N}\psi(\bm x,t_{l+1})|^2+|P_{\bm N}\psi(\bm x,t_l)|^2}{2}
            \frac{P_{\bm N}\psi(\bm x,t_{l+1})+P_{\bm N}\psi(\bm x,t_l)}{2}
        \Big].
    \end{aligned}
\end{equation}
The assumed regularity and the equation imply
\begin{equation*}
    \partial_t\psi\in C([0,T];H_{\mathrm{per}}^4),\qquad
    \partial_{tt}\psi\in C([0,T];H_{\mathrm{per}}^2),\qquad
    \partial_{ttt}\psi\in C([0,T];L^2).
\end{equation*}
Taylor estimates based on the above time regularity show that the temporal part of the residual $\eta^{l+1}$ is $O(\tau^2)$ in $L^2$ and $O(\tau)$ in $H_{\mathrm{per}}^2$.
The spatial part of $\eta^{l+1}$ is estimated using the commutation of $P_{\bm N}$ with $\Delta$, the Fourier approximation estimates \eqref{eq:fourier-approximation}, and the discrete Parseval identity.
Combining these estimates yields
\begin{equation}
    \label{eq:cn-residual-bounds}
    \|\eta^{l+1}\|_{L^2}\le C(\tau^2+h^m),\qquad
    \|\eta^{l+1}\|_{H_{\mathrm{per}}^2}\le C(\tau+h^{m-2}).
\end{equation}

        \item[\textup{(ii)}] \textit{Local solvability, stability, and uniform bounds.}
Given $\psi_h^l$, a contraction argument yields a locally unique solution $\psi_h^{l+1}$ for sufficiently small $\tau$.
With a fixed $H_{\mathrm{per}}^2$ bound on $I_{\bm N}\psi_h^l$, the contraction argument provides a bound on $\|I_{\bm N}\psi_h^{l+1}\|_{H_{\mathrm{per}}^2}$ and a time-step threshold, both independent of the spatial grid.
We rewrite \eqref{eq:cn-residual} with the time difference on the left and $\eta^{l+1}$ added to the right-hand side.
Subtracting this identity from \eqref{eq:cn-interpolated-scheme} and applying local Lipschitz estimates for functions with uniformly bounded $H_{\mathrm{per}}^2$ norms yields the stability estimate
\begin{equation*}
    \|e^{l+1}\|_{H_{\mathrm{per}}^s}
    \le(1+C\tau)\|e^l\|_{H_{\mathrm{per}}^s}
    +2\tau\|\eta^{l+1}\|_{H_{\mathrm{per}}^s},
    \qquad s=0,2,
\end{equation*}
where $C$ is independent of $\tau,h$ and $l$.
We now establish uniform $H_{\mathrm{per}}^2$ bounds by a bootstrap argument.
Assume that $\|e^j\|_{H_{\mathrm{per}}^2}\le1$ for $0\le j\le l$, so that the local construction and stability estimate apply to the next step.
For $s=2$, \eqref{eq:cn-residual-bounds} and the initial bound $\|e^0\|_{H_{\mathrm{per}}^2}\le Ch^{m-2}$ yield, by the discrete Gronwall inequality,
\begin{equation*}
    \|e^{l+1}\|_{H_{\mathrm{per}}^2}
    \le C(\tau+h^{m-2}),\qquad (l+1)\tau\le T.
\end{equation*}
For sufficiently small $\tau$ and $h$, both the initial error and this upper bound are at most $1/2$, which closes the bootstrap.
Consequently, $\psi_h^l$ is well-defined and $I_{\bm N}\psi_h^l$ is uniformly bounded in $H_{\mathrm{per}}^2$ for all $l\tau\le T$.
    
    \item[\textup{(iii)}] \textit{Global $L^2$ error estimate.}
The uniform $H_{\mathrm{per}}^2$ bounds imply uniform $L^\infty$ bounds, so the nonlinear Lipschitz constants in the stability estimate remain bounded at every time step.
Applying the stability estimate with $s=0$ and using \eqref{eq:cn-residual-bounds}, we obtain
\begin{equation*}
    \|e^{l+1}\|_{L^2}
    \le(1+C\tau)\|e^l\|_{L^2}
    +C(\tau^3+\tau h^m).
\end{equation*}
Together with $\|e^0\|_{L^2}\le Ch^m$, the discrete Gronwall inequality yields $\|e^l\|_{L^2}\le C(\tau^2+h^m)$ for all $l\tau\le T$.
Combining this bound with the Fourier projection estimate \eqref{eq:fourier-approximation} gives
\begin{equation*}
    \begin{aligned}
        \left\|(I_{\bm N}\psi_h^l)(\bm x)-\psi(\bm x,t_l)\right\|_{L^2}
        &\le\|e^l\|_{L^2}+\|P_{\bm N}\psi(\bm x,t_l)-\psi(\bm x,t_l)\|_{L^2}\\
        &\le C(\tau^2+h^m),\qquad l\tau\le T.
    \end{aligned}
\end{equation*}
This proves \eqref{eq:cn-error}.
\end{enumerate}
\end{proof}

\subsection{Exponential wave integrator}
\label{sec:ewi}
An EWI method is derived from the variation-of-constants formula: the linear part is propagated by its exponential, while the integral term is approximated.
We construct a second-order EWI Fourier pseudospectral scheme for \eqref{eq:semidiscrete-cgpe}.

\subsubsection{Fully discrete scheme}
\label{subsec:ewi-scheme}
We define
\begin{equation*}
    \mathcal L_hv=-\frac12\Delta_hv+(V_h+iG_h)v,
    \qquad
    \mathcal N_h(v)=(\beta-i\sigma)|v|^2v,
    \qquad v\in Y_{\bm N},
\end{equation*}
where the products and absolute values are taken componentwise.
The semidiscrete equation \eqref{eq:semidiscrete-cgpe-evolution} then becomes
\begin{equation}
    \label{eq:ewi-decomposition}
    i\frac{\mathrm d}{\mathrm dt}\psi_h(t)
    =\mathcal L_h\psi_h(t)+\mathcal N_h(\psi_h(t)).
\end{equation}
Applying the variation-of-constants formula over $[t_l,t_{l+1}]$ gives
\begin{equation}
    \label{eq:ewi-variation}
    \psi_h(t_{l+1})
    =e^{-i\tau\mathcal L_h}\psi_h(t_l)
    -i\int_0^\tau e^{-i(\tau-s)\mathcal L_h}
    \mathcal N_h\bigl(\psi_h(t_l+s)\bigr)\,\mathrm ds.
\end{equation}

Freezing the nonlinear term at $\mathcal N_h(\psi_h^l)$ gives a predictor $a_h^{l+1}$ for $\psi_h(t_{l+1})$.
We then approximate the nonlinear term in \eqref{eq:ewi-variation} by linear interpolation between $\mathcal N_h(\psi_h^l)$ at $s=0$ and $\mathcal N_h(a_h^{l+1})$ at $s=\tau$.
Integrating this approximation yields the \textit{second-order exponential wave integrator Fourier pseudospectral scheme (EWIFP)}.
Starting from $\psi_h^0=\psi_{0,h}$, we compute $a_h^{l+1}$ and $\psi_h^{l+1}$ for $l=0,1,\ldots$ by
\begin{subequations}
\label{eq:ewisp2-scheme}
\begin{align}
    a_h^{l+1}
    &=e^{-i\tau\mathcal{L}_h}\psi_h^l
      -i\tau\varphi_1(-i\tau\mathcal{L}_h)
       \mathcal{N}_h(\psi_h^l),
       \label{eq:ewisp2-predictor}\\
    \psi_h^{l+1}
    &=e^{-i\tau\mathcal{L}_h}\psi_h^l
      -i\tau\Bigl[
        \bigl(\varphi_1(-i\tau\mathcal{L}_h)
             -\varphi_2(-i\tau\mathcal{L}_h)\bigr)
        \mathcal{N}_h(\psi_h^l)
        +\varphi_2(-i\tau\mathcal{L}_h)
         \mathcal{N}_h(a_h^{l+1})
      \Bigr],
      \label{eq:ewisp2-update}
\end{align}
\end{subequations}
Here,
\begin{equation*}
    \varphi_1(z)=\frac{e^z-1}{z},
    \qquad
    \varphi_2(z)=\frac{e^z-1-z}{z^2},
    \qquad z\ne0,
\end{equation*}
with $\varphi_1(0)=1$ and $\varphi_2(0)=1/2$.
The operators $\varphi_1(-i\tau\mathcal L_h)$ and $\varphi_2(-i\tau\mathcal L_h)$ are defined by the power series of these entire functions.

\begin{remark}
In several exponential-type integrators for the conservative GPE ($G\equiv0$ and $\sigma=0$), the linear propagator contains only $-\frac12\Delta_h$, while $V_h$ is treated explicitly in the integral term \cite{ref33,ref34}.
We include both $V_h$ and $G_h$ in $\mathcal L_h$ to capture the full linear evolution.
For illustration, when $\beta=\sigma=0$, the EWIFP scheme becomes
\begin{equation*}
    \psi_h^{l+1}=e^{-i\tau\mathcal L_h}\psi_h^l,
\end{equation*}
which reproduces the exact semidiscrete evolution if the exponential is evaluated exactly.
Treating $V_h$ and $G_h$ explicitly generally introduces time discretization errors even in this simple example.
\end{remark}

EWIFP \eqref{eq:ewisp2-scheme} requires the actions of $e^{-i\tau\mathcal L_h}$, $\varphi_1(-i\tau\mathcal L_h)$, and $\varphi_2(-i\tau\mathcal L_h)$ on grid functions.
For spatially varying $V_h+iG_h$, the operator $\mathcal L_h$ is not diagonal in the Fourier basis, so these actions cannot be evaluated by FFT alone.
We approximate them using an Arnoldi--Krylov method \cite{ref41,ref42}.
For each nonzero input grid function $v$, the Arnoldi process constructs an orthonormal basis for the Krylov subspace generated by $-i\tau\mathcal L_h$ and $v$, together with a small Hessenberg matrix.
The required actions are then approximated by evaluating the matrix functions on this reduced matrix and expressing the results in the Krylov basis.
With exact matrix-function actions, EWIFP provides a second-order approximation to the semidiscrete mass evolution \eqref{eq:discrete mass evolution law} on a fixed spatial grid.
It does not generally preserve the density profiles or pump--decay balance of discrete stationary states.

\subsubsection{Error estimate}
\label{subsec:ewi-convergence}

\begin{theorem}[Error estimate of EWIFP]
\label{thm:ewi-error}
Let $T>0$ and $m\ge4$.
Assume that $\psi_0,V,G\in H_{\mathrm{per}}^m(\Omega)$ and that \eqref{eq:cgpe-truncated} admits an exact solution $\psi(\bm x,t)\in L^\infty(0,T;H_{\mathrm{per}}^m(\Omega))$.
Let $\psi_h^l$ be generated by the EWIFP scheme \eqref{eq:ewisp2-scheme} with $\psi_h^0=\psi_{0,h}$, assuming that the matrix-function actions are evaluated exactly.
Set $h=\max\{h_x,h_y\}$ and assume $\kappa^{-1}\le h_x/h_y\le\kappa$ for a fixed constant $\kappa\ge1$.
There exists a constant $C>0$ such that, for sufficiently small $\tau$ and $h$,
\begin{equation}
    \label{eq:ewi-error}
    \max_{0\le l\tau\le T}
    \left\|
        (I_{\bm N}\psi_h^l)(\bm x)-\psi(\bm x,t_l)
    \right\|_{L^2}
    \le C\bigl(\tau^2+h^m\bigr).
\end{equation}
The constant $C$ may depend on $m,T,\Omega,\kappa,\beta,\sigma$, $\psi_0,V,G$, and $\psi$, but is independent of $\tau,h_x,h_y$, and $l$.
\end{theorem}

\begin{proof}
    We outline the main steps of the proof, based on one-step defect estimates, stability, and a bootstrap argument.
    For $v\in X_{\bm N}$, let $v_h=(v(\bm x_{\bm j}))_{\bm j\in\mathcal J_{\bm N}}$ denote its grid values and define
\begin{equation*}
    \mathcal L v\coloneq I_{\bm N}(\mathcal L_hv_h),\qquad \mathcal N(v)\coloneq I_{\bm N}\bigl(\mathcal N_h(v_h)\bigr).
\end{equation*}
The power-series definitions imply that for $v\in X_{\bm N}$,
\begin{equation*}
    e^{-i\tau\mathcal L}v=I_{\bm N}\bigl(e^{-i\tau\mathcal L_h}v_h\bigr),\qquad \varphi_j(-i\tau\mathcal L)v=I_{\bm N}\bigl(\varphi_j(-i\tau\mathcal L_h)v_h\bigr),\quad j=1,2.
\end{equation*}
Applying $I_{\bm N}$ to \eqref{eq:ewisp2-scheme} and taking $P_{\bm N}\psi(\bm x,t_l)$ as input, we define $a_\ast^{l+1},\psi_\ast^{l+1}\in X_{\bm N}$ by
\begin{equation*}
    \begin{aligned}
        a_\ast^{l+1}
        &=e^{-i\tau\mathcal L}P_{\bm N}\psi(\bm x,t_l)-i\tau\varphi_1(-i\tau\mathcal L)\mathcal N(P_{\bm N}\psi(\bm x,t_l)),\\
        \psi_\ast^{l+1}
        &=e^{-i\tau\mathcal L}P_{\bm N}\psi(\bm x,t_l)-i\tau(\varphi_1-\varphi_2)(-i\tau\mathcal L)\mathcal N(P_{\bm N}\psi(\bm x,t_l))\\
        &\quad-i\tau\varphi_2(-i\tau\mathcal L)\mathcal N(a_\ast^{l+1}).
    \end{aligned}
\end{equation*}
We define the error $e^l$ for $l\tau\le T$ and the one-step defect $d^{l+1}$ for $(l+1)\tau\le T$ by
\begin{equation*}
    e^l=I_{\bm N}\psi_h^l-P_{\bm N}\psi(\bm x,t_l),\qquad d^{l+1}=P_{\bm N}\psi(\bm x,t_{l+1})-\psi_\ast^{l+1}.
\end{equation*}

\begin{enumerate}
   \item[\textup{(i)}] \textit{One-step defect estimates.}
Comparing the variation-of-constants formula for $P_{\bm N}\psi$ with the corrected step gives
\begin{equation}
    \label{eq:ewi-defect-decomposition}
    \begin{aligned}
        d^{l+1}={}&-i\int_0^\tau e^{-i(\tau-\theta)\mathcal L}\Big[g_{\bm N}(\theta)-\Big(1-\frac{\theta}{\tau}\Big)g_{\bm N}(0)-\frac{\theta}{\tau}g_{\bm N}(\tau)\Big]\,\mathrm d\theta\\
        &-i\tau\varphi_2(-i\tau\mathcal L)\left[g_{\bm N}(\tau)-\mathcal N(a_\ast^{l+1})\right]-i\int_0^\tau e^{-i(\tau-\theta)\mathcal L}r_{\bm N}(\bm x,t_l+\theta)\,\mathrm d\theta,
    \end{aligned}
\end{equation}
where $g_{\bm N}(\theta)=\mathcal N(P_{\bm N}\psi(\bm x,t_l+\theta))$ and
\begin{equation*}
    \begin{aligned}
        r_{\bm N}(\bm x,t)={}&P_{\bm N}\bigl[(V+iG)\psi(\bm x,t)+(\beta-i\sigma)|\psi(\bm x,t)|^2\psi(\bm x,t)\bigr]\\
        &-I_{\bm N}\bigl[(V+iG)P_{\bm N}\psi(\bm x,t)+(\beta-i\sigma)|P_{\bm N}\psi(\bm x,t)|^2P_{\bm N}\psi(\bm x,t)\bigr].
    \end{aligned}
\end{equation*}
The residual $r_{\bm N}$ arises from projecting \eqref{eq:cgpe-truncated} and subtracting the pseudospectral terms.
Under the assumed regularity, the equation and standard Fourier approximation properties yield
\begin{equation*}
    \begin{aligned}
        &\sup_{0\le t\le T}\|r_{\bm N}(t)\|_{H_{\mathrm{per}}^s}\le Ch^{m-s},\qquad s=0,2,\\
        &\sup_{0\le\theta\le\tau}\left(\|g_{\bm N}'(\theta)\|_{H_{\mathrm{per}}^2}+\|g_{\bm N}''(\theta)\|_{L^2}\right)\le C.
    \end{aligned}
\end{equation*}
Discrete $L^2$ estimates give a grid-independent bound for $e^{-it\mathcal L}$ in $L^2$ for $0\le t\le T$.
The corresponding bound in $H_{\mathrm{per}}^2$ follows from the Duhamel formula and Gronwall's inequality.
Bounds for $\varphi_j(-i\tau\mathcal L)$ follow from their integral representations.
We use the above bounds to estimate the three terms on the right-hand side of \eqref{eq:ewi-defect-decomposition}.
The bounds on $g_{\bm N}'$ and $g_{\bm N}''$ imply that the first term is $O(\tau^2)$ in $H_{\mathrm{per}}^2$ and $O(\tau^3)$ in $L^2$.
For the second term, comparison of the predictor with the variation-of-constants formula gives
\begin{equation*}
    \|a_\ast^{l+1}(\bm x)-P_{\bm N}\psi(\bm x,t_{l+1})\|_{H_{\mathrm{per}}^s}=O(\tau^2+\tau h^{m-s}),\qquad s=0,2.
\end{equation*}
This also ensures a uniform $H_{\mathrm{per}}^2$ bound on $a_\ast^{l+1}$, so the local Lipschitz property of $\mathcal N$ implies that the second term is $O(\tau^3+\tau^2h^{m-s})$ in $H_{\mathrm{per}}^s$.
The residual bound implies that the third term is $O(\tau h^{m-s})$ in $H_{\mathrm{per}}^s$, $s=0,2$.
Combining the three estimates yields
\begin{equation}
    \label{eq:ewi-defect-bounds}
    \|d^{l+1}\|_{L^2}\le C\bigl(\tau^3+\tau h^m\bigr),\qquad \|d^{l+1}\|_{H_{\mathrm{per}}^2}\le C\bigl(\tau^2+\tau h^{m-2}\bigr),
\end{equation}
uniformly for $(l+1)\tau\le T$ and sufficiently small $\tau,h$, with $C$ independent of $\tau,h_x,h_y$, and $l$.

\item[\textup{(ii)}] \textit{Stability and uniform bounds.}
To establish uniform $H_{\mathrm{per}}^2$ bounds by a bootstrap argument, we set $M=1+\sup_{0\le t\le T}\|\psi(\bm x,t)\|_{H_{\mathrm{per}}^2}$.
For inputs with $H_{\mathrm{per}}^2$ norms at most $M$, the predictor formula gives uniform $H_{\mathrm{per}}^2$ bounds for the corresponding predictors.
The growth bound $\|e^{-i\tau\mathcal L}v\|_{H_{\mathrm{per}}^s}\le e^{C\tau}\|v\|_{H_{\mathrm{per}}^s}$ for $v\in X_{\bm N}$, the uniform bounds for $\varphi_j(-i\tau\mathcal L)$, and the local Lipschitz property of $\mathcal N$ on these bounded sets yield, for sufficiently small $\tau$,
\begin{equation}
    \label{eq:ewi-stability}
    \|I_{\bm N}\psi_h^{l+1}-\psi_\ast^{l+1}\|_{H_{\mathrm{per}}^s}\le(1+C\tau)\|e^l\|_{H_{\mathrm{per}}^s},\qquad s=0,2.
\end{equation}
Suppose that $\|e^j\|_{H_{\mathrm{per}}^2}\le1$ for $0\le j\le l$, so that both $I_{\bm N}\psi_h^j$ and $P_{\bm N}\psi(\bm x,t_j)$ have $H_{\mathrm{per}}^2$-norm at most $M$.
Using $e^{j+1}=I_{\bm N}\psi_h^{j+1}-\psi_\ast^{j+1}-d^{j+1}$, \eqref{eq:ewi-stability}, and \eqref{eq:ewi-defect-bounds}, we obtain
\begin{equation*}
    \|e^{j+1}\|_{H_{\mathrm{per}}^2}\le(1+C\tau)\|e^j\|_{H_{\mathrm{per}}^2}+C\bigl(\tau^2+\tau h^{m-2}\bigr),\qquad 0\le j\le l.
\end{equation*}
Together with the initial estimate $\|e^0\|_{H_{\mathrm{per}}^2}=\|(I_{\bm N}-P_{\bm N})\psi_0\|_{H_{\mathrm{per}}^2}\le Ch^{m-2}$, this recursion gives
\begin{equation}
    \label{eq:ewi-H2-bound}
    \|e^{l+1}\|_{H_{\mathrm{per}}^2}\le C\bigl(\tau+h^{m-2}\bigr),\qquad (l+1)\tau\le T.
\end{equation}
For sufficiently small $\tau$ and $h$, both the initial error and the right-hand side of \eqref{eq:ewi-H2-bound} are at most $1/2$.
This closes the bootstrap argument and establishes $\|I_{\bm N}\psi_h^l\|_{H_{\mathrm{per}}^2}\le M$ for all $l\tau\le T$, together with uniform $H_{\mathrm{per}}^2$ bounds for the corresponding predictors.

\item[\textup{(iii)}] \textit{Global $L^2$ error estimate.}
The uniform $H_{\mathrm{per}}^2$ bounds established above allow us to apply \eqref{eq:ewi-stability} with $s=0$ at every time step.
Combining this stability estimate with the error relation and \eqref{eq:ewi-defect-bounds} gives
\begin{equation*}
    \|e^{l+1}\|_{L^2}\le(1+C\tau)\|e^l\|_{L^2}+C\bigl(\tau^3+\tau h^m\bigr).
\end{equation*}
Since $\|e^0\|_{L^2}=\|(I_{\bm N}-P_{\bm N})\psi_0\|_{L^2}\le Ch^m$, the discrete Gronwall inequality yields $\|e^l\|_{L^2}\le C(\tau^2+h^m)$ for all $l\tau\le T$.
Adding the Fourier projection error and using \eqref{eq:fourier-approximation}, we obtain
\begin{equation*}
    \begin{aligned}
        \|(I_{\bm N}\psi_h^l)(\bm x)-\psi(\bm x,t_l)\|_{L^2}
        &\le\|e^l\|_{L^2}+\|P_{\bm N}\psi(\bm x,t_l)-\psi(\bm x,t_l)\|_{L^2}\\
        &\le C\bigl(\tau^2+h^m\bigr),\qquad l\tau\le T.
    \end{aligned}
\end{equation*}
This proves \eqref{eq:ewi-error}.
\end{enumerate}
\end{proof}

\section{Numerical experiments}
\label{sec:experiments}
We present numerical experiments to assess the accuracy, computational efficiency, and stationary-state preservation of the three schemes.
We also use TSFP and CNFP to simulate the long-time dynamics.

\subsection{Accuracy and computational efficiency}
\label{subsec:short-time}
In this subsection, we examine the accuracy and computational efficiency of TSFP \eqref{eq:tsfp2-scheme}, CNFP \eqref{eq:cn-fully-discrete}, and EWIFP \eqref{eq:ewisp2-scheme}.
In practical computations, we consider the domain $\Omega = [-15,15]^2$. The trapping potential, pump profile, nonlinear coefficients and initial condition are given by 
\begin{equation*}
    V(\bm{x}) = \frac{1}{2}(x^2 + y^2), \quad G(\bm{x}) = 2.2 e^{-\frac{x^2 + y^2}{4}}, \quad \beta = 0.5,\quad  \sigma = 0.15,\quad \psi_0(\bm{x}) = \pi^{-1/2}e^{-\frac{x^2+y^2}{2}}
\end{equation*}
For CNFP \eqref{eq:cn-fully-discrete}, we set $\varepsilon=10^{-12}$ in the stopping criterion \eqref{eq:cn-stopping}.
At each fixed-point iteration, the linear system is solved by GMRES with a relative tolerance of $10^{-13}$, using the previous iterate as the initial guess.
For EWIFP \eqref{eq:ewisp2-scheme}, we use a maximum Krylov subspace dimension of $m_{\max}=20$.
Each Arnoldi process terminates when $h_{m+1,m}<10^{-14}$ or $m=m_{\max}$.
The temporal and spatial accuracy tests are performed at $T=1$, whereas the computational efficiency tests are performed at $T=1/16$.

\subsubsection{Temporal and spatial convergence}
\label{subsubsec:temporal-spatial-convergence}

\begin{figure}[htbp]
    \centering
    \begin{subfigure}[t]{0.48\linewidth}
        \centering
        \includegraphics[width=\linewidth]{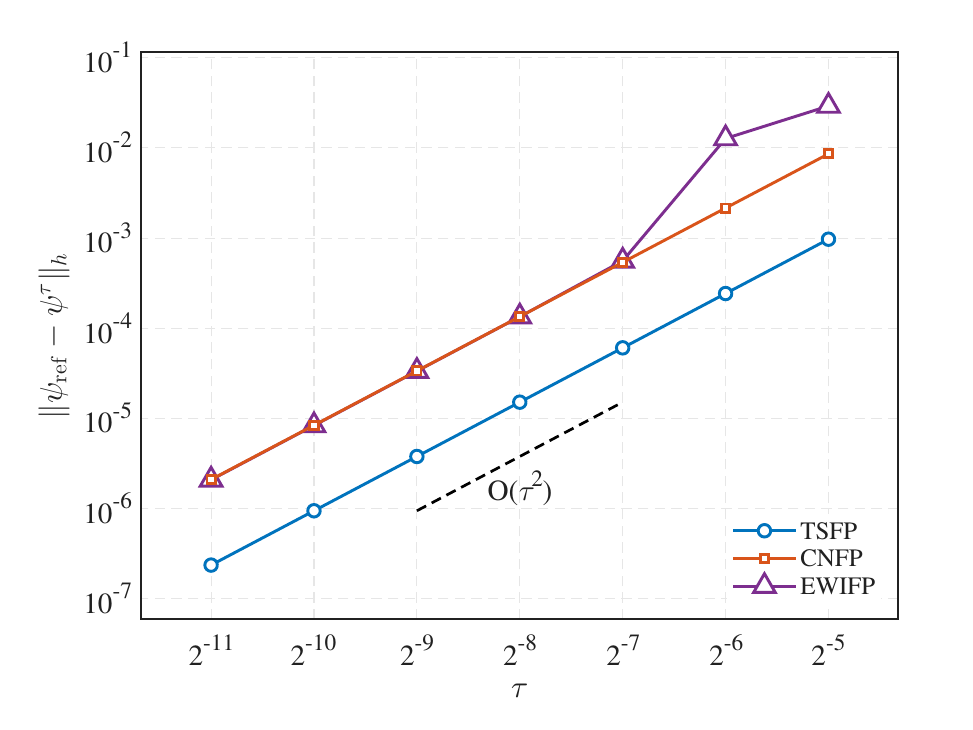}
        \caption{Temporal convergence with $N_x=N_y=1024$.}
        \label{fig:temporal-convergence}
    \end{subfigure}
    % %\hfill
    \begin{subfigure}[t]{0.48\linewidth}
        \centering
        \includegraphics[width=\linewidth]{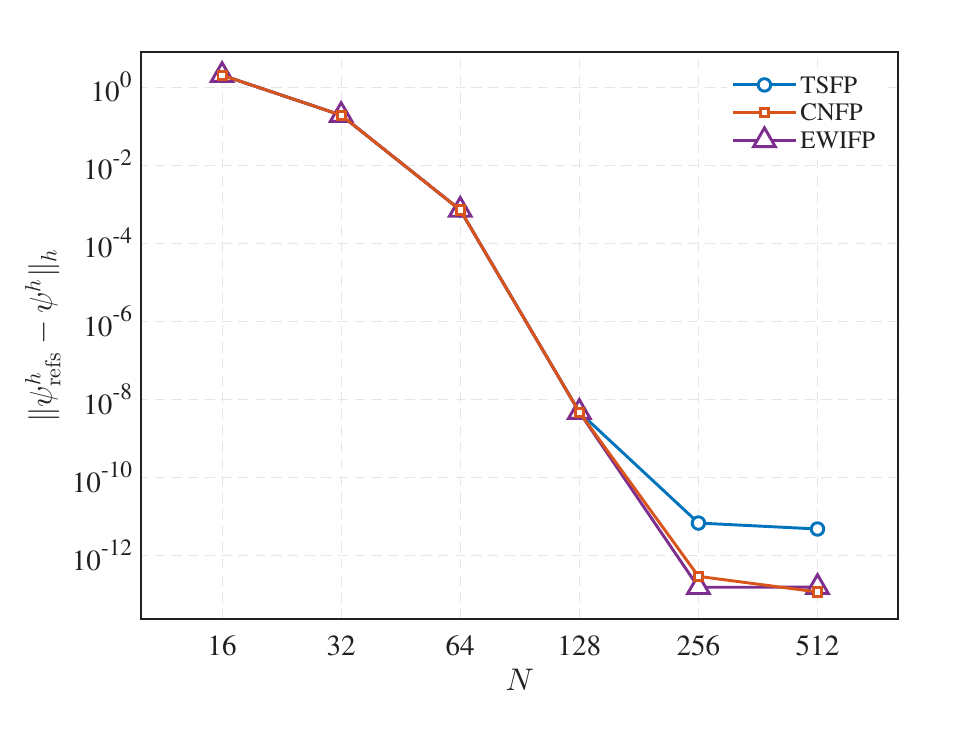}
        \caption{Spatial convergence  with $\tau=10^{-4}$.}
        \label{fig:spatial-convergence}
    \end{subfigure}
    \caption{Temporal and spatial convergence.}
    \label{fig:temporal-spatial-convergence}
\end{figure}

To examine temporal accuracy, let $\psi_{\mathrm{ref}}$ denote the common reference solution at $T=1$, computed using a modified fourth-order time-splitting Fourier pseudospectral method with $N_x=N_y=1024$ and $\tau_{\mathrm{ref}}=10^{-4}$, following Thalhammer and Thalhammer-Thurner (arXiv:2601.19838, 2026).
For each scheme, $\psi^\tau$ denotes the numerical solution at $T=1$ computed on the same spatial grid with time step $\tau=2^{-5},2^{-6},\ldots,2^{-11}$.
We measure the temporal error by $\|\psi_{\mathrm{ref}}-\psi^\tau\|_h$.
Figure~\ref{fig:temporal-convergence} shows that all three schemes achieve second-order temporal accuracy for sufficiently small time steps.

To examine spatial accuracy, we compute a separate reference solution $\psi_{\mathrm{refs}}$ at $T=1$ for each scheme, using that scheme with $N_x=N_y=1024$ and $\tau=10^{-4}$.
With the same time step, let $\psi^h$ denote the numerical solution at $T=1$ on a spatial grid with $N_x=N_y=N$, where $N=16,32,64,128,256,512$.
The reference solution is restricted to each coarse grid, and the resulting grid function is denoted by $\psi_{\mathrm{refs}}^h$.
We measure the spatial error by $\|\psi_{\mathrm{refs}}^h-\psi^h\|_h$.
Figure~\ref{fig:spatial-convergence} shows that the spatial errors decrease rapidly as $N$ increases before reaching an error plateau, consistent with spectral accuracy in space.

\subsubsection{Computational efficiency}
\label{subsubsec:short-time-efficiency}
We compare computational efficiency using $N_x=N_y=1024$ and $\tau=2^{-5},2^{-6},\ldots,2^{-11}$.
Errors are measured by $\|\psi_{\mathrm{ref}}-\psi^\tau\|_h$ at $T=1/16$, where $\psi_{\mathrm{ref}}$ is computed using the modified fourth-order method introduced above on the same grid with $\tau_{\mathrm{ref}}=10^{-4}$.
For each configuration, one untimed warm-up step precedes three runs from the same initial condition, and the computation time $t$ is the median elapsed time of the time-stepping loop.
Tests use MATLAB R2025b on an Apple silicon Mac with 16~GB of memory and a maximum of 10 computational threads.

\begin{figure}[htbp]
    \centering
    \includegraphics[width=0.75\linewidth]{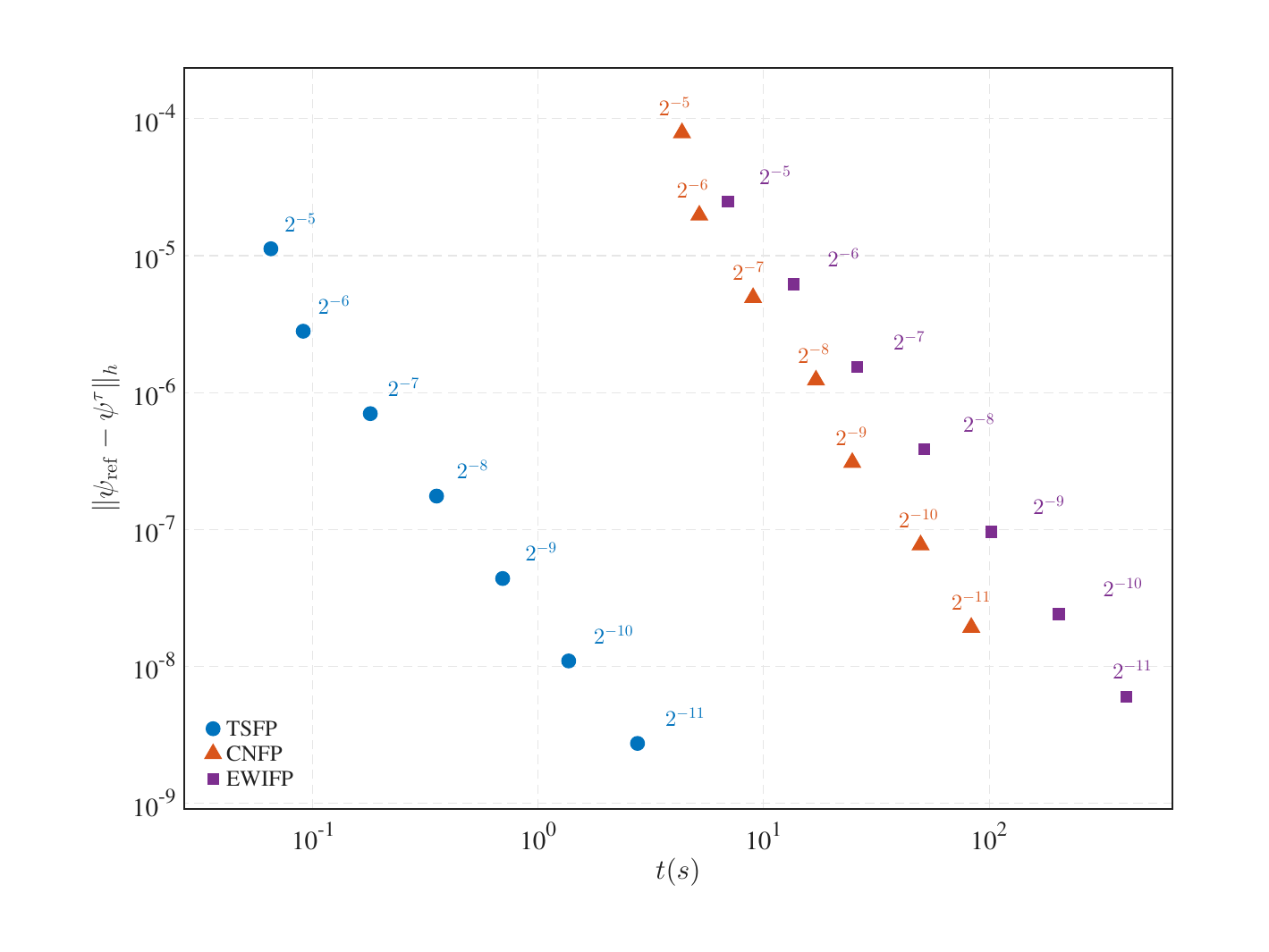}
    \caption{Numerical errors $\|\psi_{\mathrm{ref}}-\psi^\tau\|_h$ versus computation times $t$ at $T=1/16$ with $N_x=N_y=1024$. Each point is labeled with its time step $\tau$.}
    \label{fig:short-time-efficiency}
\end{figure}

Figure~\ref{fig:short-time-efficiency} shows that TSFP requires the least computation time at comparable accuracy, followed by CNFP and EWIFP.
Table~\ref{tab:short-time-step-time} reports the average computation time per step, obtained by dividing $t$ by the number of time steps $T/\tau$.

\begin{table}[htbp]
    \centering
    \setlength{\belowcaptionskip}{8pt}
    \renewcommand{\arraystretch}{1.2}
    \setlength{\tabcolsep}{7pt}
    \caption{Average computation times per step (in seconds) at $T=1/16$ with $N_x=N_y=1024$.}
    \label{tab:short-time-step-time}
    \begin{tabular}{lccccccc}
        \toprule
        \multirow[c]{2}{*}[-0.8ex]{Scheme} & \multicolumn{7}{c}{Time step $\tau$} \\
        \cmidrule(lr){2-8}
               & $2^{-5}$ & $2^{-6}$ & $2^{-7}$ & $2^{-8}$ & $2^{-9}$ & $2^{-10}$ & $2^{-11}$ \\
        \midrule
        TSFP   & 0.0327 & 0.0227 & 0.0225 & 0.0222 & 0.0218 & 0.0213 & 0.0216 \\
        CNFP   & 2.17   & 1.30   & 1.12   & 1.07   & 0.772  & 0.776  & 0.651  \\
        EWIFP  & 3.47   & 3.40   & 3.24   & 3.22   & 3.20   & 3.18   & 3.17   \\
        \bottomrule
    \end{tabular}
\end{table}

\subsection{Preservation of discrete stationary states}
\label{subsec:stationary-preservation}

Using the exact evolution of a discrete stationary state as a reference, we assess the stationary-state preservation of the three schemes.
The computational domain is $\Omega=[-15,15]^2$, with $N_x=N_y=256$ and
\begin{equation*}
    V(\bm{x})=\frac12(x^2+y^2), \qquad G(\bm{x})=2.2e^{-(x^2+y^2)/4}, \qquad \beta=0.5, \qquad \sigma=0.15.
\end{equation*}

To obtain a discrete stationary state $\phi_h$ as the common initial value for the three schemes, we solve \eqref{eq:discrete-stationary-state} by Newton iteration.
The initial guess is obtained by interpolating a radially symmetric stationary solution onto the spatial grid and using its chemical potential, both computed from the radial boundary-value problem \cite{ref12}.
We set the absolute Newton residual tolerance to $10^{-12}$ and the relative GMRES tolerance for solving the linearized systems to $10^{-13}$.
One Newton step yields $\phi_h$ with $\mu_h\approx5.61000135835207$ and
\begin{equation*}
    \Big\|-\frac12\Delta_h\phi_h+(V_h+\beta|\phi_h|^2)\phi_h+i(G_h-\sigma|\phi_h|^2)\phi_h-\mu_h\phi_h\Big\|_{h,\infty}
    \approx2.45\times10^{-13}.
\end{equation*}

For CNFP \eqref{eq:cn-fully-discrete}, we set $\varepsilon=10^{-11}$ in \eqref{eq:cn-stopping} and use a relative GMRES tolerance of $10^{-12}$ at each fixed-point iteration.
For EWIFP \eqref{eq:ewisp2-scheme}, we set $m_{\max}=20$ and terminate each Arnoldi process when $h_{m+1,m}<10^{-14}$ or $m=m_{\max}$.
Starting from the common initial value $\psi_h^0=\phi_h$, we compute the numerical solutions up to $T=20$ with $\tau=0.01,\,0.005,\,0.0025,\,0.00125$.
The reference solution is the stationary orbit of \eqref{eq:semidiscrete-cgpe-evolution},
\begin{equation*}
    \psi_h^{\mathrm{ref}}(t)=e^{-i\mu_h t}\phi_h.
\end{equation*}
At $t_l=l\tau\leq T$, we measure the relative wave-function, stationary-orbit, and density errors, respectively, by
\begin{equation*}
    \begin{aligned}
        E_{\mathrm{wave}}(t_l)
        =\frac{\|\psi_h^l-\psi_h^{\mathrm{ref}}(t_l)\|_h}{\|\phi_h\|_h},\quad
        E_{\mathrm{orb}}(t_l)
        =\min_{\theta\in\mathbb{R}}\frac{\|\psi_h^l-e^{i\theta}\phi_h\|_h}{\|\phi_h\|_h},\quad
        E_{\rho}(t_l)
        =\frac{\bigl\||\psi_h^l|^2-|\phi_h|^2\bigr\|_h}{\bigl\||\phi_h|^2\bigr\|_h}.
    \end{aligned}
\end{equation*}

\begin{figure}[htbp]
    \centering
    \includegraphics[width=0.95\linewidth]{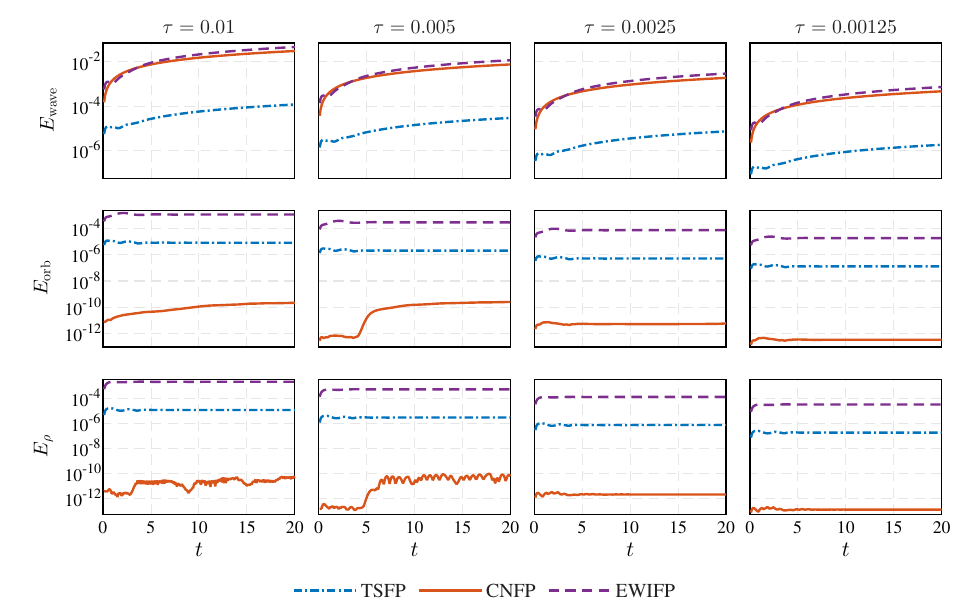}
    \caption{Relative wave-function, stationary-orbit, and density errors (top to bottom) for TSFP, CNFP, and EWIFP over $0\leq t\leq20$.
    The columns correspond to $\tau=0.01$, $0.005$, $0.0025$, and $0.00125$, from left to right.}
    \label{fig:stationary-errors}
\end{figure}

\begin{figure}[htbp]
    \centering
    \includegraphics[width=0.95\linewidth]{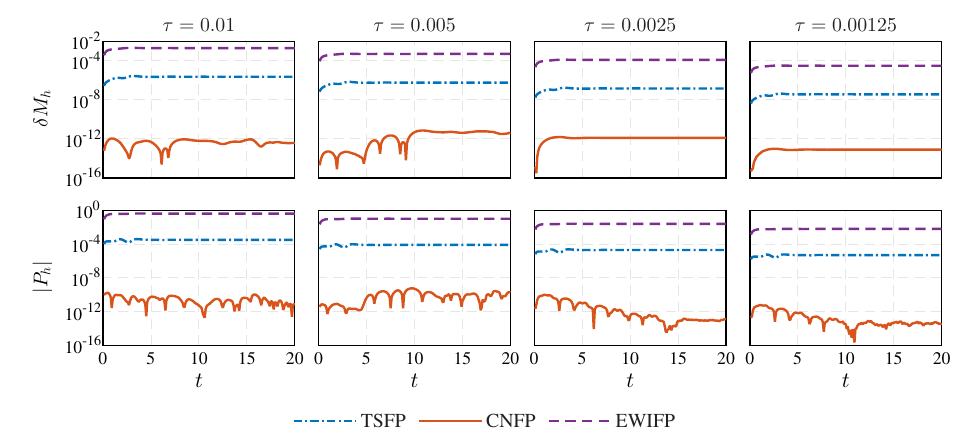}
    \caption{Relative mass drift $\delta M_h$ (top row) and magnitude of the discrete pump--decay term $|\mathcal{P}_h|$ (bottom row) for TSFP, CNFP, and EWIFP over $0\leq t\leq20$.
    The columns correspond to $\tau=0.01$, $0.005$, $0.0025$, and $0.00125$, from left to right.}
    \label{fig:stationary-mass-pump}
\end{figure}

Figure~\ref{fig:stationary-errors} compares the errors for the four time steps.
After the initial transients, the wave-function errors grow approximately linearly in time.
TSFP yields the smallest wave-function errors, whereas CNFP and EWIFP produce larger errors of comparable magnitude.
For TSFP and EWIFP, the stationary-orbit and density errors approach approximately constant levels, with lower values for TSFP.
CNFP yields the smallest stationary-orbit and density errors, indicating that its larger wave-function error is primarily due to accumulated global phase error, consistent with Theorem~\ref{thm:cn-stationary-preservation}.
We also monitor the relative mass drift
\begin{equation*}
    \delta M_h(\psi_h^l)=\frac{\bigl|M_h(\psi_h^l)-M_h(\phi_h)\bigr|}{M_h(\phi_h)},
\end{equation*}
and the discrete pump--decay term $\mathcal{P}_h(\psi_h^l)$ defined in \eqref{eq:discrete-gain-loss-functional}.
Figure~\ref{fig:stationary-mass-pump} shows that CNFP maintains the discrete mass and pump--decay balance to high accuracy for all four time steps.
For TSFP and EWIFP, $\delta M_h$ and $|\mathcal P_h|$ approach approximately constant nonzero levels, with substantially smaller values for TSFP.

\subsection{Long-time dynamics}
We investigate the long-time evolution governed by \eqref{eq:cgpe-truncated}.
For the main experiments, the computational domain is $\Omega=[-15,15]^2$, and the model parameters are
\begin{equation}
    \label{eq:long-time-paras}
    V(\bm{x})=\frac12(x^2+y^2), \qquad
    \beta=0.5, \qquad \sigma=0.15, \qquad
    G(\bm{x})=
    \begin{cases}
        2.2, & x^2+y^2<R^2,\\
        0, & x^2+y^2\geq R^2,
    \end{cases}
\end{equation}
with pump radius $R=5.5$.
The potential $V$ describes harmonic confinement~\cite{ref9}, while $G$ retains the sharp cutoff adopted in~\cite{ref9} as an idealization of experimentally realized flat-top pumping profiles~\cite{ref6,ref7}.
We compute up to $T=200$ from the perturbed Gaussian initial condition
\begin{equation}
    \label{eq:long-time-initial}
    \psi_0(\bm{x})=
    e^{-(x^2+y^2)/2}
    \left[1+0.001\left(x+2y+i(x^2-y^2)\right)\right].
\end{equation}

\subsubsection{Long-time dynamical states}
Since the preceding experiments show that EWIFP \eqref{eq:ewisp2-scheme} is computationally expensive, we focus on TSFP \eqref{eq:tsfp2-scheme} and CNFP \eqref{eq:cn-fully-discrete} for the main long-time simulations.
For temporal refinement, we compare $\tau=2^{-8},2^{-9},2^{-10},2^{-11}$ with $N_x=N_y=384$.
For spatial refinement, we fix $\tau=2^{-11}$ and take $N_x=N_y=N$ with $N=128,192,256,384$.
For CNFP, we set $\varepsilon=10^{-10}$ in the stopping criterion \eqref{eq:cn-stopping} and solve each linear system by GMRES with a relative tolerance of $10^{-11}$.
We examine the density profiles together with the discrete mass $M_h$ \eqref{eq:discrete-mass}, energy $E_h$ \eqref{eq:discrete-energy} and the discrete approximation $L_{z,h}$ of the angular momentum
\begin{equation*}
    L_z(t)=\int_\Omega \overline{\psi(\bm x,t)}
    \left[-i\left(x\partial_y-y\partial_x\right)\psi(\bm x,t)\right]
    \,\mathrm{d}\bm{x}.
\end{equation*}

\begin{figure}[htbp]
    \centering
    \includegraphics[width=0.9\linewidth]
    {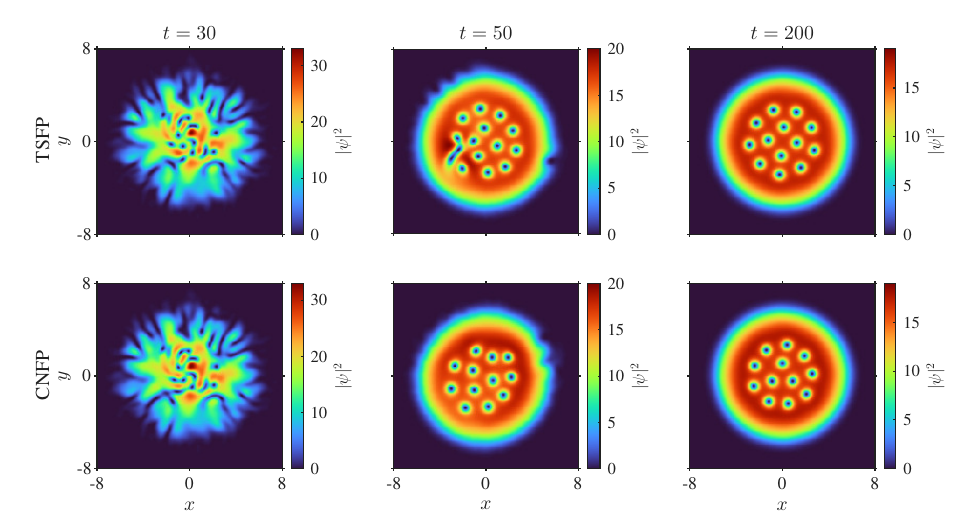}
    \caption{
    Density evolution computed by TSFP (top row) and CNFP (bottom row) with $N=384$ and $\tau=2^{-11}$.
    }
    \label{fig:long-time-density}
\end{figure}

\begin{figure}[!htbp]
    \centering
    \includegraphics[width=0.9\linewidth]
    {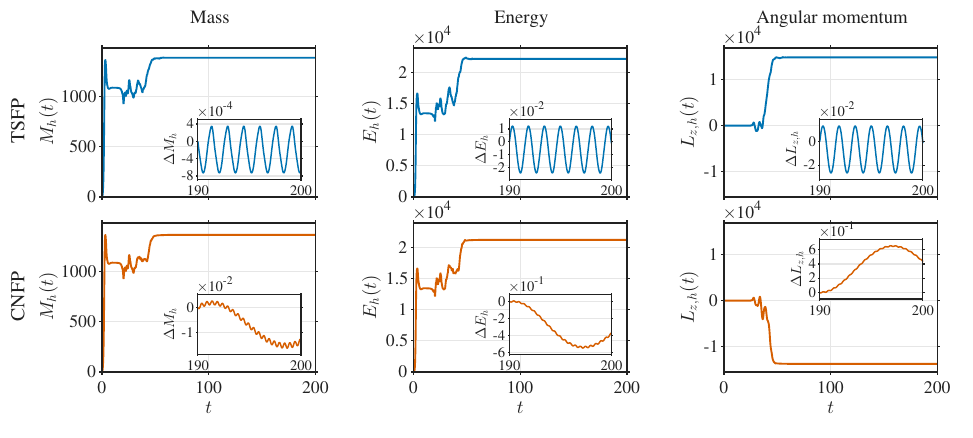}
    \caption{
    Mass $M_h$, energy $E_h$, and angular momentum $L_{z,h}$ (from left to right) for TSFP (top row) and CNFP (bottom row), with $N=384$ and $\tau=2^{-11}$.
    The insets show $\Delta Q(t)=Q(t)-Q(190)$ for $190\leq t\leq200$, where $Q=M_h,E_h,L_{z,h}$.
    }
    \label{fig:long-time-diagnostics}
\end{figure}

\begin{figure}[htbp]
    \centering
    \includegraphics[width=0.95\linewidth]
    {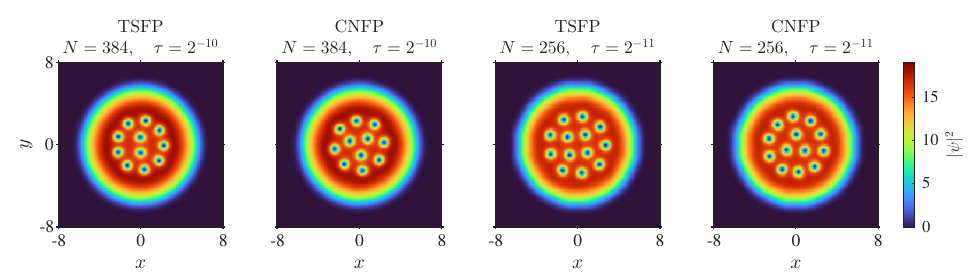}
\caption{Final density profiles $|\psi|^2$ computed by TSFP and CNFP at $t=200$ for different time steps and spatial resolutions.}
    \label{fig:long-time-discretization}
\end{figure}

Figure~\ref{fig:long-time-density} shows the density evolution computed by TSFP and CNFP with $N_x=N_y=384$ and $\tau=2^{-11}$.
After an initial transient, both numerical solutions develop persistent vortex patterns, while their mass, energy, and angular momentum settle near distinct levels with small oscillations or slow drifts (Figure~\ref{fig:long-time-diagnostics}).
These observations indicate that the solutions have approached relatively stable long-time states.
Figure~\ref{fig:long-time-discretization} shows representative density profiles at $t=200$, illustrating that the final density patterns may vary with the time step and spatial resolution.
The corresponding mass, energy, and angular momentum may also settle near different late-time levels, as summarized in Table~\ref{tab:long-time-statistics}, where $n_v$ denotes the vortex count at $t=200$, and the late-time average of $Q\in\{M_h,E_h,L_{z,h}\}$ is defined by
\begin{equation*}
    \langle Q\rangle=\frac{1}{10}\int_{190}^{200}Q(t)\,\mathrm{d}t.
\end{equation*}
Vortices are identified from phase winding around grid cells, excluding detections in the low-density exterior.

\begin{table}[htbp]
    \centering
    \small
    \setlength{\tabcolsep}{4pt}
    \caption{Vortex counts $n_v$ and late-time averages $\langle \cdot\rangle$ for TSFP and CNFP.}
    \label{tab:long-time-statistics}
    \begin{tabular}{ccrrrrrrrr}
        \toprule
        & & \multicolumn{4}{c}{TSFP} & \multicolumn{4}{c}{CNFP} \\
        \cmidrule(lr){3-6}\cmidrule(lr){7-10}
        $N$ & $\tau$ & $n_v$ & $\langle M_h\rangle$ & $\langle E_h\rangle$ & $\langle L_{z,h}\rangle$ & $n_v$ & $\langle M_h\rangle$ & $\langle E_h\rangle$ & $\langle L_{z,h}\rangle$ \\
        \midrule
        384 & $2^{-11}$ & 13 & 1388.5 & 22186.2 & 14815.8 & 12 & 1367.4 & 21238.4 & -13757.2 \\
        \midrule
        384 & $2^{-8}$  & 13 & 1388.2 & 22173.1 & 14803.9 & 15 & 1419.6 & 23866.5 & 16678.4 \\
        384 & $2^{-9}$  & 12 & 1367.4 & 21238.5 & 13757.3 & 13 & 1388.2 & 22172.6 & -14803.6 \\
        384 & $2^{-10}$ & 11 & 1342.3 & 20234.8 & 12627.2 & 11 & 1342.6 & 20257.6 & 12648.1 \\
        \midrule
        128 & $2^{-11}$ & 13 & 1393.4 & 22303.6 & -14877.0 & 13 & 1393.7 & 22317.7 & -14889.6 \\
        192 & $2^{-11}$ & 11 & 1342.1 & 20245.0 & -12639.9 & 11 & 1342.1 & 20244.8 & -12639.7 \\
        256 & $2^{-11}$ & 13 & 1386.4 & 22134.3 & 14781.8 & 13 & 1386.1 & 22121.4 & 14770.3 \\
        \bottomrule
    \end{tabular}
\end{table}

To examine whether the observed sensitivity is specific to the Fourier treatment of the sharp pump, we perform auxiliary comparisons.
We use TSFP with a smooth pump and a time-splitting finite-difference scheme (TSFD) with both sharp and smooth pumps.
TSFD combines second-order Strang splitting in time with the centered finite-difference Laplacian defined in Remark~\ref{rem:finite-difference}.
All auxiliary simulations use $N=384$ and the initial condition \eqref{eq:long-time-initial}.
For the smooth-pump cases, we retain $V(\bm x)$, $\beta$, and $\sigma$ as specified in \eqref{eq:long-time-paras} and replace only $G(\bm x)$ by
\begin{equation*}
    G_s(\bm{x})=1.1\left[1-\tanh\left(\frac{x^2+y^2-R^2}{0.8R}\right)\right],\qquad R = 5.5.
\end{equation*}
Here, $G_s(\bm x)$ is a smooth approximation of $G(\bm x)$, with the sharp cutoff at $x^2+y^2=R^2$ replaced by a smooth transition.
For consistency, $E_h$ and $L_{z,h}$ are evaluated using Fourier pseudospectral derivatives for both TSFP and TSFD.
Table~\ref{tab:pump-controls} shows that different time steps may produce different vortex counts and late-time diagnostic levels in all three auxiliary comparisons.
The persistence of this sensitivity under pump smoothing and a change of spatial discretization indicates that it is not specific to the Fourier treatment of the sharp cutoff.

\begin{table}[htbp]
    \centering
    \small
    \setlength{\tabcolsep}{2.5pt}
    \caption{Auxiliary long-time statistics for TSFP and TSFD at $N=384$.}
    \label{tab:pump-controls}
    \begin{tabular}{c*{3}{rrrr}}
        \toprule
        & \multicolumn{4}{c}{TSFP, smooth pump} & \multicolumn{4}{c}{TSFD, sharp pump} & \multicolumn{4}{c}{TSFD, smooth pump} \\
        \cmidrule(lr){2-5}\cmidrule(lr){6-9}\cmidrule(lr){10-13}
        $\tau$ & $n_v$ & $\langle M_h\rangle$ & $\langle E_h\rangle$ & $\langle L_{z,h}\rangle$ & $n_v$ & $\langle M_h\rangle$ & $\langle E_h\rangle$ & $\langle L_{z,h}\rangle$ & $n_v$ & $\langle M_h\rangle$ & $\langle E_h\rangle$ & $\langle L_{z,h}\rangle$ \\
        \midrule
        $2^{-10}$ & 12 & 1339.7 & 20556.0 & 13367.1 & 12 & 1366.8 & 21252.9 & 13769.9 & 14 & 1378.4 & 22379.7 & -15366.0 \\
        $2^{-11}$ & 12 & 1339.7 & 20556.2 & 13367.3 & 13 & 1388.0 & 22203.4 & 14833.0 & 13 & 1360.7 & 21513.6 & -14411.8 \\
        $2^{-12}$ & 14 & 1378.8 & 22359.5 & 15343.0 & 14 & 1405.1 & 23076.0 & 15814.1 & 13 & 1360.4 & 21504.5 & -14403.9 \\
        \bottomrule
    \end{tabular}
\end{table}

\subsubsection{Vortex rotation}
We track individual vortex cores over $190\le t\le200$ to characterize the rotation of the computed long-time states.
The mean angular velocity of each vortex is computed as
\begin{equation*}
    \overline{\omega}=\frac{\theta(200)-\theta(190)}{10},
\end{equation*}
where $\theta(t)$ denotes its unwrapped polar angle about the origin, with counterclockwise rotation taken as positive.

\begin{figure}[htbp]
    \centering
    \begin{subfigure}[t]{0.48\linewidth}
        \centering
        \includegraphics[width=\linewidth]{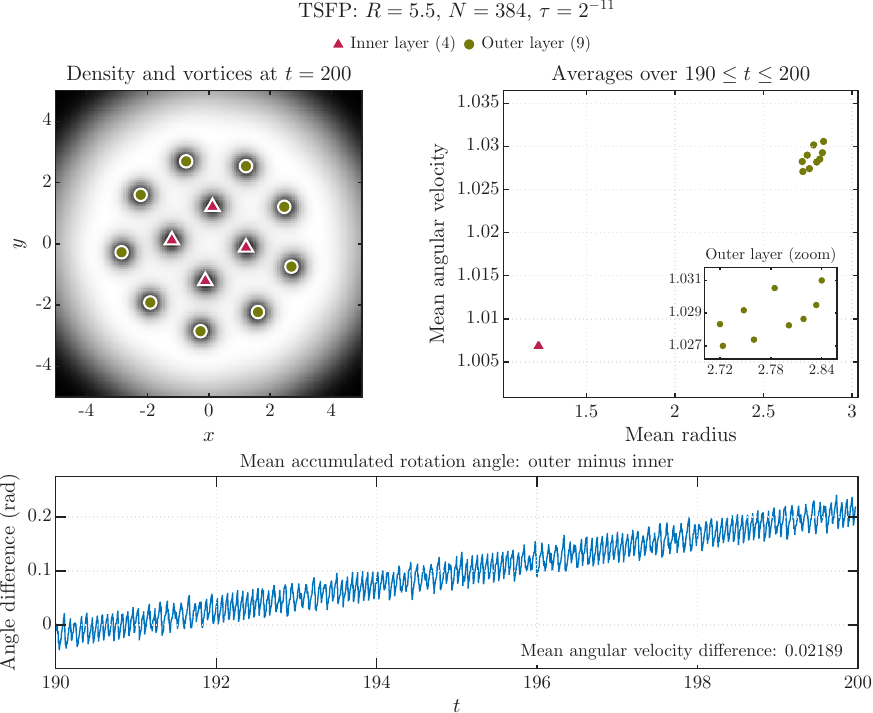}
        \caption{TSFP}
        \label{fig:vortex-rotation-tsfp}
    \end{subfigure}
    \hspace{0.02\linewidth}
    \begin{subfigure}[t]{0.48\linewidth}
        \centering
        \includegraphics[width=\linewidth]{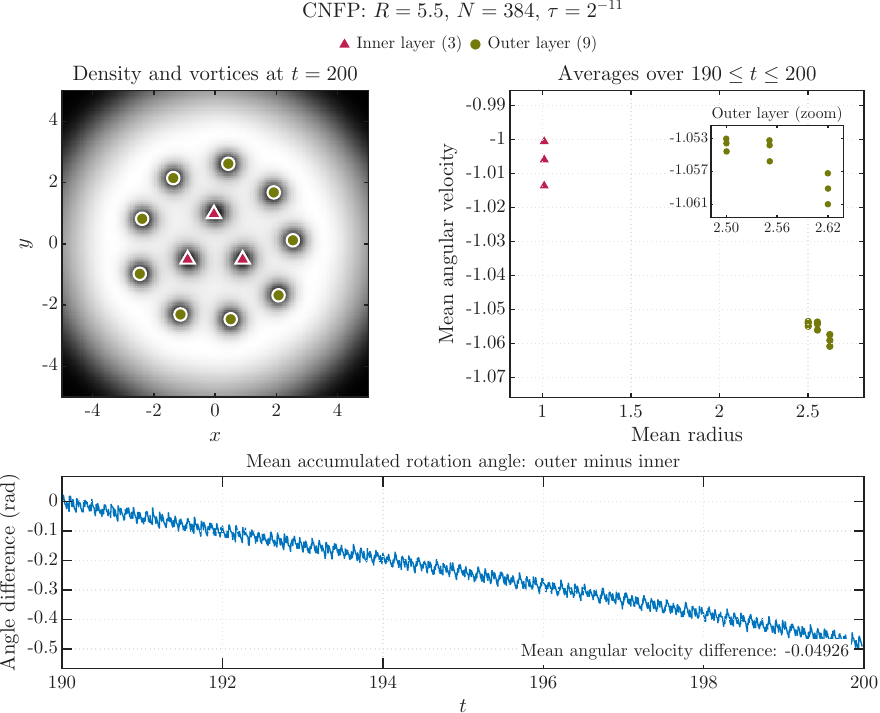}
        \caption{CNFP}
        \label{fig:vortex-rotation-cnfp}
    \end{subfigure}
    \caption{Vortex rotation for TSFP and CNFP over $[190,200]$.
Upper panels: vortex positions at $t=200$ (left) and mean angular velocity versus mean radius (right), with the outer layer enlarged in the inset.
Lower panel: difference in mean angular displacement (outer minus inner), measured from $t=190$.}
    \label{fig:vortex-rotation}
\end{figure}

Figure~\ref{fig:vortex-rotation} shows the results for TSFP and CNFP with $N=384$ and $\tau=2^{-11}$.
Both computed states exhibit different mean angular velocities in the inner and outer vortex layers.
The resulting relative angular drift between the layers shows that these vortex patterns do not rotate rigidly.
Similar radial differences in mean angular velocity are also observed at other time steps and spatial resolutions in the refinement studies.

For the parameters and initial data considered, the numerical solutions can approach relatively stable long-time regimes whose density profiles and diagnostic levels may depend on the numerical discretization.
Similar sensitivity is also observed in the auxiliary comparisons with smooth pumping and finite differences, providing numerical evidence that the system may admit multiple long-time states.
For the computed states with layered vortex structures, radial differences in mean angular velocity indicate that these patterns do not rotate rigidly.

\section{Conclusions}
\label{sec:conclusion}

In this work, using a common Fourier pseudospectral discretization in space, we have constructed and compared second-order time-splitting, Crank--Nicolson, and exponential wave integrator schemes for the Gross--Pitaevskii equation with pump and decay.
Under suitable regularity assumptions, we have established fully discrete error estimates for all three schemes over finite time intervals, and numerical experiments confirm second-order convergence in time and spectral accuracy in space.
TSFP is the most computationally efficient scheme at comparable accuracy in the tests considered.
Under a time-step restriction, CNFP preserves discrete stationary states up to a global phase factor and maintains their pump--decay balance.

Long-time simulations with fixed model parameters and initial data show that TSFP and CNFP solutions can approach relatively stable regimes, with mass, energy, and angular momentum exhibiting small oscillations or slow drifts at late times.
The density profiles and diagnostic levels of these computed states may vary with the numerical scheme, time step, and spatial resolution.
This sensitivity is also observed in the temporal and spatial refinement studies and in auxiliary comparisons with smooth pumping and finite differences, providing numerical evidence that the system may admit multiple long-time states.
For the computed long-time states with layered vortex structures, vortex tracking reveals different mean angular velocities in different radial layers, indicating that these vortex patterns do not rotate rigidly.

\section*{Acknowledgments}
Y. Cai acknowledges support from the National Natural Science Foundation of China under Grant No.~12571412 and No.~12171041.
Y. Chen acknowledges support from the National Natural Science Foundation of China under Grant No.~12504091.
X. Ruan acknowledges support from the National Natural Science Foundation of China under Grant No.~12201436.
The authors declare no competing interests.

\section*{Data and code availability}
The MATLAB code and numerical data are available from the corresponding author upon reasonable request.

\bibliographystyle{cicp-num}
\begingroup
\interlinepenalty=10000 % Keep each bibliography entry on one page.
\bibliography{reference}

\begin{thebibliography}{10}
\expandafter\ifx\csname url\endcsname\relax
  \def\url#1{\texttt{#1}}\fi
\expandafter\ifx\csname urlprefix\endcsname\relax\def\urlprefix{URL }\fi
\expandafter\ifx\csname href\endcsname\relax
  \def\href#1#2{#2} \def\path#1{#1}\fi

\bibitem{ref3}
O.~Penrose, L.~Onsager, \textrm{{Bose--Einstein} condensation and liquid helium}, \emph{Phys. Rev.} 104~(3) (1956) 576--584.
\newblock \href {https://doi.org/10.1103/PhysRev.104.576} {\path{doi:10.1103/PhysRev.104.576}}.

\bibitem{ref4}
A.~J. Leggett, \textrm{{Bose--Einstein} condensation in the alkali gases: Some fundamental concepts}, \emph{Rev. Mod. Phys.} 73~(2) (2001) 307--356.
\newblock \href {https://doi.org/10.1103/RevModPhys.73.307} {\path{doi:10.1103/RevModPhys.73.307}}.

\bibitem{ref5}
A.~Griffin, D.~W. Snoke, S.~Stringari (Eds.), {Bose--Einstein} condensation, Cambridge University Press, 1995.
\newblock \href {https://doi.org/10.1017/CBO9780511524240} {\path{doi:10.1017/CBO9780511524240}}.

\bibitem{ref1}
M.~H. Anderson, J.~R. Ensher, M.~R. Matthews, C.~E. Wieman, E.~A. Cornell, \textrm{Observation of {Bose--Einstein} condensation in a dilute atomic vapor}, \emph{Science} 269~(5221) (1995) 198--201.
\newblock \href {https://doi.org/10.1126/science.269.5221.198} {\path{doi:10.1126/science.269.5221.198}}.

\bibitem{ref2}
K.~B. Davis, M.-O. Mewes, M.~R. Andrews, N.~J. van Druten, D.~S. Durfee, D.~M. Kurn, W.~Ketterle, \textrm{{Bose--Einstein} condensation in a gas of sodium atoms}, \emph{Phys. Rev. Lett.} 75~(22) (1995) 3969--3973.
\newblock \href {https://doi.org/10.1103/PhysRevLett.75.3969} {\path{doi:10.1103/PhysRevLett.75.3969}}.

\bibitem{ref10}
C.~Weisbuch, M.~Nishioka, A.~Ishikawa, Y.~Arakawa, \textrm{Observation of the coupled exciton-photon mode splitting in a semiconductor quantum microcavity}, \emph{Phys. Rev. Lett.} 69~(23) (1992) 3314--3317.
\newblock \href {https://doi.org/10.1103/PhysRevLett.69.3314} {\path{doi:10.1103/PhysRevLett.69.3314}}.

\bibitem{ref11}
H.~Deng, H.~Haug, Y.~Yamamoto, \textrm{Exciton-polariton {Bose--Einstein} condensation}, \emph{Rev. Mod. Phys.} 82~(2) (2010) 1489--1537.
\newblock \href {https://doi.org/10.1103/RevModPhys.82.1489} {\path{doi:10.1103/RevModPhys.82.1489}}.

\bibitem{ref7}
J.~Kasprzak, M.~Richard, S.~Kundermann, A.~Baas, P.~Jeambrun, J.~M.~J. Keeling, F.~M. Marchetti, M.~H. Szyma{\'n}ska, R.~Andr{\'e}, J.~L. Staehli, V.~Savona, P.~B. Littlewood, B.~Deveaud, L.~S. Dang, \textrm{{Bose--Einstein} condensation of exciton polaritons}, \emph{Nature} 443 (2006) 409--414.
\newblock \href {https://doi.org/10.1038/nature05131} {\path{doi:10.1038/nature05131}}.

\bibitem{ref8}
M.~Wouters, I.~Carusotto, \textrm{Excitations in a nonequilibrium {Bose--Einstein} condensate of exciton polaritons}, \emph{Phys. Rev. Lett.} 99~(14) (2007) 140402.
\newblock \href {https://doi.org/10.1103/PhysRevLett.99.140402} {\path{doi:10.1103/PhysRevLett.99.140402}}.

\bibitem{ref9}
J.~Keeling, N.~G. Berloff, \textrm{Spontaneous rotating vortex lattices in a pumped decaying condensate}, \emph{Phys. Rev. Lett.} 100~(25) (2008) 250401.
\newblock \href {https://doi.org/10.1103/PhysRevLett.100.250401} {\path{doi:10.1103/PhysRevLett.100.250401}}.

\bibitem{ref12}
J.~Sierra, A.~Kasimov, P.~Markowich, R.-M. Weish{\"a}upl, \textrm{On the {Gross--Pitaevskii} equation with pumping and decay: stationary states and their stability}, \emph{J. Nonlinear Sci.} 25~(3) (2015) 709--739.
\newblock \href {https://doi.org/10.1007/s00332-015-9239-8} {\path{doi:10.1007/s00332-015-9239-8}}.

\bibitem{ref13}
J.~Cuevas, A.~S. Rodrigues, R.~Carretero-Gonz{\'a}lez, P.~G. Kevrekidis, D.~J. Frantzeskakis, \textrm{Nonlinear excitations, stability inversions, and dissipative dynamics in quasi-one-dimensional polariton condensates}, \emph{Phys. Rev. B} 83~(24) (2011) 245140.
\newblock \href {https://doi.org/10.1103/PhysRevB.83.245140} {\path{doi:10.1103/PhysRevB.83.245140}}.

\bibitem{ref45}
E.~H. Lieb, R.~Seiringer, J.~Yngvason, \textrm{Bosons in a trap: A rigorous derivation of the {Gross--Pitaevskii} energy functional}, \emph{Phys. Rev. A} 61~(4) (2000) 043602.
\newblock \href {https://doi.org/10.1103/PhysRevA.61.043602} {\path{doi:10.1103/PhysRevA.61.043602}}.

\bibitem{ref16}
W.~Bao, Y.~Cai, \textrm{Mathematical theory and numerical methods for {Bose--Einstein} condensation}, \emph{Kinet. Relat. Models} 6~(1) (2013) 1--135.
\newblock \href {https://doi.org/10.3934/krm.2013.6.1} {\path{doi:10.3934/krm.2013.6.1}}.

\bibitem{ref46}
W.~Bao, Q.~Du, \textrm{Computing the ground state solution of {Bose--Einstein} condensates by a normalized gradient flow}, \emph{SIAM J. Sci. Comput.} 25~(5) (2004) 1674--1697.
\newblock \href {https://doi.org/10.1137/S1064827503422956} {\path{doi:10.1137/S1064827503422956}}.

\bibitem{ref47}
W.~Bao, I.-L. Chern, F.~Y. Lim, \textrm{Efficient and spectrally accurate numerical methods for computing ground and first excited states in {Bose--Einstein} condensates}, \emph{J. Comput. Phys.} 219~(2) (2006) 836--854.
\newblock \href {https://doi.org/10.1016/j.jcp.2006.04.019} {\path{doi:10.1016/j.jcp.2006.04.019}}.

\bibitem{ref44}
H.~Hajaiej, S.~Ibrahim, N.~Masmoudi, \textrm{Ground state solutions of the complex {Gross Pitaevskii} equation associated to exciton-polariton {Bose--Einstein} condensates}, \emph{J. Math. Pures Appl.} 148 (2021) 1--23.
\newblock \href {https://doi.org/10.1016/j.matpur.2021.01.010} {\path{doi:10.1016/j.matpur.2021.01.010}}.

\bibitem{ref22}
P.~Henning, A.~M{\aa}lqvist, \textrm{The finite element method for the time-dependent {Gross--Pitaevskii} equation with angular momentum rotation}, \emph{SIAM J. Numer. Anal.} 55~(2) (2017) 923--952.
\newblock \href {https://doi.org/10.1137/15M1009172} {\path{doi:10.1137/15M1009172}}.

\bibitem{ref26}
X.~Antoine, W.~Bao, C.~Besse, \textrm{Computational methods for the dynamics of the nonlinear {Schr{\"o}dinger/Gross--Pitaevskii} equations}, \emph{Comput. Phys. Commun.} 184~(12) (2013) 2621--2633.
\newblock \href {https://doi.org/10.1016/j.cpc.2013.07.012} {\path{doi:10.1016/j.cpc.2013.07.012}}.

\bibitem{ref15}
W.~Bao, D.~Jaksch, P.~A. Markowich, \textrm{Numerical solution of the {Gross--Pitaevskii} equation for {Bose--Einstein} condensation}, \emph{J. Comput. Phys.} 187~(1) (2003) 318--342.
\newblock \href {https://doi.org/10.1016/S0021-9991(03)00102-5} {\path{doi:10.1016/S0021-9991(03)00102-5}}.

\bibitem{ref18}
G.~Strang, \textrm{On the construction and comparison of difference schemes}, \emph{SIAM J. Numer. Anal.} 5~(3) (1968) 506--517.
\newblock \href {https://doi.org/10.1137/0705041} {\path{doi:10.1137/0705041}}.

\bibitem{ref17}
W.~Bao, J.~Shen, \textrm{A fourth-order time-splitting {Laguerre--Hermite} pseudospectral method for {Bose--Einstein} condensates}, \emph{SIAM J. Sci. Comput.} 26~(6) (2005) 2010--2028.
\newblock \href {https://doi.org/10.1137/030601211} {\path{doi:10.1137/030601211}}.

\bibitem{ref19}
W.~Bao, H.~Li, J.~Shen, \textrm{A generalized-{Laguerre--Fourier--Hermite} pseudospectral method for computing the dynamics of rotating {Bose--Einstein} condensates}, \emph{SIAM J. Sci. Comput.} 31~(5) (2009) 3685--3711.
\newblock \href {https://doi.org/10.1137/080739811} {\path{doi:10.1137/080739811}}.

\bibitem{ref20}
G.~D. Akrivis, V.~A. Dougalis, O.~A. Karakashian, \textrm{On fully discrete {Galerkin} methods of second-order temporal accuracy for the nonlinear {Schr{\"o}dinger} equation}, \emph{Numer. Math.} 59~(1) (1991) 31--53.
\newblock \href {https://doi.org/10.1007/BF01385769} {\path{doi:10.1007/BF01385769}}.

\bibitem{ref21}
W.~Bao, Y.~Cai, \textrm{Optimal error estimates of finite difference methods for the {Gross--Pitaevskii} equation with angular momentum rotation}, \emph{Math. Comp.} 82~(281) (2013) 99--128.
\newblock \href {https://doi.org/10.1090/S0025-5718-2012-02617-2} {\path{doi:10.1090/S0025-5718-2012-02617-2}}.

\bibitem{ref24}
M.~Hochbruck, A.~Ostermann, \textrm{Exponential integrators}, \emph{Acta Numer.} 19 (2010) 209--286.
\newblock \href {https://doi.org/10.1017/S0962492910000048} {\path{doi:10.1017/S0962492910000048}}.

\bibitem{ref23}
E.~Celledoni, D.~Cohen, B.~Owren, \textrm{Symmetric exponential integrators with an application to the cubic {Schr{\"o}dinger} equation}, \emph{Found. Comput. Math.} 8~(3) (2008) 303--317.
\newblock \href {https://doi.org/10.1007/s10208-007-9016-7} {\path{doi:10.1007/s10208-007-9016-7}}.

\bibitem{ref25}
W.~Bao, C.~Wang, \textrm{Optimal error bounds on the exponential wave integrator for the nonlinear {Schr{\"o}dinger} equation with low regularity potential and nonlinearity}, \emph{SIAM J. Numer. Anal.} 62~(1) (2024) 93--118.
\newblock \href {https://doi.org/10.1137/23M155414X} {\path{doi:10.1137/23M155414X}}.

\bibitem{ref39}
F.~I. Moxley, III, T.~Byrnes, B.~Ma, Y.~Yan, W.~Dai, \textrm{A {G-FDTD} scheme for solving multi-dimensional open dissipative {Gross--Pitaevskii} equations}, \emph{J. Comput. Phys.} 282 (2015) 303--316.
\newblock \href {https://doi.org/10.1016/j.jcp.2014.11.021} {\path{doi:10.1016/j.jcp.2014.11.021}}.

\bibitem{ref40}
H.~Gargoubi, T.~Guillet, S.~Jaziri, J.~Balti, B.~Guizal, \textrm{Polariton condensation threshold investigation through the numerical resolution of the generalized {Gross--Pitaevskii} equation}, \emph{Phys. Rev. E} 94~(4) (2016) 043310.
\newblock \href {https://doi.org/10.1103/PhysRevE.94.043310} {\path{doi:10.1103/PhysRevE.94.043310}}.

\bibitem{ref27}
L.~N. Trefethen, Spectral methods in {MATLAB}, SIAM, 2000.
\newblock \href {https://doi.org/10.1137/1.9780898719598} {\path{doi:10.1137/1.9780898719598}}.

\bibitem{ref28}
J.~Shen, T.~Tang, L.-L. Wang, Spectral methods: algorithms, analysis and applications, Springer Science \& Business Media, 2011.
\newblock \href {https://doi.org/10.1007/978-3-540-71041-7} {\path{doi:10.1007/978-3-540-71041-7}}.

\bibitem{ref29}
X.~Antoine, J.~Shen, Q.~Tang, \textrm{Scalar auxiliary variable/{Lagrange} multiplier based pseudospectral schemes for the dynamics of nonlinear {Schr{\"o}dinger/Gross--Pitaevskii} equations}, \emph{J. Comput. Phys.} 437 (2021) 110328.
\newblock \href {https://doi.org/10.1016/j.jcp.2021.110328} {\path{doi:10.1016/j.jcp.2021.110328}}.

\bibitem{ref43}
C.~Canuto, A.~Quarteroni, \textrm{Approximation results for orthogonal polynomials in {Sobolev} spaces}, \emph{Math. Comp.} 38~(157) (1982) 67--86.
\newblock \href {https://doi.org/10.1090/S0025-5718-1982-0637287-3} {\path{doi:10.1090/S0025-5718-1982-0637287-3}}.

\bibitem{ref30}
W.~Bao, Y.~Ma, C.~Wang, \textrm{Optimal error bounds on time-splitting methods for the nonlinear {Schr{\"o}dinger} equation with low regularity potential and nonlinearity}, \emph{Math. Models Methods Appl. Sci.} 34~(5) (2024) 803--844.
\newblock \href {https://doi.org/10.1142/S0218202524500155} {\path{doi:10.1142/S0218202524500155}}.

\bibitem{ref31}
J.~Crank, P.~Nicolson, \textrm{A practical method for numerical evaluation of solutions of partial differential equations of the heat-conduction type}, \emph{Proc. Cambridge Philos. Soc.} 43~(1) (1947) 50--67.
\newblock \href {https://doi.org/10.1017/S0305004100023197} {\path{doi:10.1017/S0305004100023197}}.

\bibitem{ref32}
R.~J. LeVeque, Finite difference methods for ordinary and partial differential equations: steady-state and time-dependent problems, SIAM, 2007.
\newblock \href {https://doi.org/10.1137/1.9780898717839} {\path{doi:10.1137/1.9780898717839}}.

\bibitem{ref33}
W.~Bao, C.~Wang, \textrm{An explicit and symmetric exponential wave integrator for the nonlinear {Schr{\"o}dinger} equation with low regularity potential and nonlinearity}, \emph{SIAM J. Numer. Anal.} 62~(4) (2024) 1901--1928.
\newblock \href {https://doi.org/10.1137/23M1615656} {\path{doi:10.1137/23M1615656}}.

\bibitem{ref34}
Y.~Alama~Bronsard, \textrm{Error analysis of a class of semi-discrete schemes for solving the {Gross--Pitaevskii} equation at low regularity}, \emph{J. Comput. Appl. Math.} 418 (2023) 114632.
\newblock \href {https://doi.org/10.1016/j.cam.2022.114632} {\path{doi:10.1016/j.cam.2022.114632}}.

\bibitem{ref41}
Y.~Saad, \textrm{Analysis of some {Krylov} subspace approximations to the matrix exponential operator}, \emph{SIAM J. Numer. Anal.} 29~(1) (1992) 209--228.
\newblock \href {https://doi.org/10.1137/0729014} {\path{doi:10.1137/0729014}}.

\bibitem{ref42}
J.~Niesen, W.~M. Wright, \textrm{Algorithm 919: A {Krylov} subspace algorithm for evaluating the {$\varphi$}-functions appearing in exponential integrators}, \emph{ACM Trans. Math. Softw.} 38~(3) (2012) 22:1--22:19.
\newblock \href {https://doi.org/10.1145/2168773.2168781} {\path{doi:10.1145/2168773.2168781}}.

\bibitem{ref6}
G.~Roumpos, M.~Lohse, W.~H. Nitsche, J.~Keeling, M.~H. Szyma{\'n}ska, P.~B. Littlewood, A.~L{\"o}ffler, S.~H{\"o}fling, L.~Worschech, A.~Forchel, Y.~Yamamoto, \textrm{Power-law decay of the spatial correlation function in exciton-polariton condensates}, \emph{Proc. Natl. Acad. Sci. U.S.A.} 109~(17) (2012) 6467--6472.
\newblock \href {https://doi.org/10.1073/pnas.1107970109} {\path{doi:10.1073/pnas.1107970109}}.

\end{thebibliography}
\endgroup

\end{document}